\documentclass[12-pt,a4paper,reqno]{article}
\DeclareUnicodeCharacter{0302}{\^}
\usepackage[utf8]{inputenc}
\usepackage{xcolor}
\usepackage[ left=2.500cm, right=2.500cm]{geometry}
\usepackage{amsmath}
\usepackage{amsthm}
\usepackage{enumitem}
\usepackage{booktabs}
\usepackage{tabularx}
\usepackage{graphicx}
\usepackage{amsfonts}
\usepackage{amssymb}
\usepackage{graphicx}
\usepackage{placeins}
\usepackage[T1]{fontenc}
\usepackage{mathtools}  
\usepackage{bm}    
\usepackage{algorithm}
\usepackage{algpseudocode}   
\usepackage{float}           
\usepackage{titlesec}

\usepackage[style=numeric, maxnames=99, backend=biber]{biblatex}
\usepackage{hyperref}
\usepackage{tikz}
\usetikzlibrary{arrows.meta,calc}

\hypersetup{
    colorlinks=true,
    linkcolor=blue,
    urlcolor=blue,
    citecolor=blue
}
\newtheorem{theorem}{Theorem}

\newtheorem{remark}{Remark}

\newtheorem{lemma}{Lemma}
\newtheorem{corollary}{Corollary}
\newtheorem{assumption}{Assumption}
\newtheorem{proposition}{Proposition}

\titleformat{\subsection}[runin]
  {\normalfont\bfseries\color{black}\fontsize{10.8}{12.5}\selectfont}
  {\thesubsection.}
  {0.5em}
  {}
  [.\;]

\titleformat{\subsubsection}[runin]
  {\normalfont\bfseries\color{black}\normalsize}
  {\thesubsubsection.}
  {0.5em}
  {}
  [.\;]

\titlespacing*{\subsection}
  {0pt}{1.1ex plus 0.2ex minus 0.1ex}{0.5em}

\titlespacing*{\subsubsection}
  {0pt}{0.8ex plus 0.2ex minus 0.1ex}{0.45em}

\begin{document}
\title{Invariant Multi-Marginal Optimal Transport}

\providecommand{\Tr}{\textup{Tr}}
  \providecommand{\comment}[2][Unknown author]{%
    \leavevmode
    \noindent\vskip.3cm%
    \fbox{%
      \parbox{0.95\linewidth}{%
        \footnotesize\color{blue}{#1: {#2}}}
      }%
      \vskip.3cm%
      \noindent
    }%

\providecommand{\dx}{\,\mathrm{d}x}
\providecommand{\dy}{\,\mathrm{d}y}
\providecommand{\dt}{\,\mathrm{d}t}
\providecommand{\ds}{\,\mathrm{d}s}
\providecommand{\dz}{\,\mathrm{d}z}
\providecommand{\dmu}{\,\mathrm{d}\mu}
\providecommand{\drho}{\,\mathrm{d}\rho}
\newcommand{\Skew}{\operatorname{skew}}
\providecommand{\Tr}{\mathrm{Tr}}
\newcommand{\tria}{\mathcal{T}}

\providecommand{\argmin}{\mathop{\mathrm{arg\,min}}}
\providecommand{\argmax}{\mathop{\mathrm{arg\,max}}}

\providecommand{\Tr}{\textup{Tr}}

\author{Kevine Meugang Toukam\footnote{Universität Leipzig, Fakultät für Mathematik und Informatik, Augustusplatz 10, 04109 Leipzig,
Germany and Max Planck Institute for Mathematics in the Sciences, 04103 Leipzig, Germany}}
    
\date{\today}
\maketitle

\begin{abstract}
We study multi-marginal optimal transport under independent global transformations of the marginals. We first introduce a static invariant MMOT problem and establish existence of optimal alignments, a diagonal gauge reduction, and a comparison with pointwise quotient relaxation. For convex costs covered by the dynamical formulation of Pass--Shenfeld \cite{pass2025dynamical}, we derive an invariant moving-frame problem and prove an exact dynamic--static equivalence. The connected group $SO(d)^n$ appears dynamically, while the full orthogonal group $O(d)^n$ is recovered through finitely many reflection branches. For quadratic barycentric costs, the invariant problem becomes a Procrustes--Wasserstein barycenter problem, and for Gaussian marginals we obtain explicit optimal values, alignments, barycenter covariances, and optimal couplings. Finally, under suitable fixed-endpoint action assumptions, we formulate an intrinsic Riemannian version of the Pass--Shenfeld dynamic problem through fixed-endpoint actions and extend the moving-frame construction to isometric Lie-group actions. A finite-volume primal--dual computation illustrates the moving-frame dynamics for three planar marginals.
\end{abstract}

\section{Introduction}
\label{sec:introduction}

Multi-marginal optimal transport (MMOT) studies the simultaneous coupling of
several probability measures through a common cost. Given probability measures
\(\mu_1,\ldots,\mu_n\) on \(\mathbb R^d\) and a cost
\(C:(\mathbb R^d)^n\to\mathbb R\cup\{+\infty\}\), the classical problem is
to minimize
\[
    \int C(x_1,\ldots,x_n)\,d\gamma(x_1,\ldots,x_n)
\]
over all \(\gamma\in\Pi(\mu_1,\ldots,\mu_n)\). Its structure is by now
well understood in a number of important settings, although the geometry of
optimal couplings depends strongly on the choice of the multi-marginal cost;
see, for instance, \cite{pass2015multi} and the references therein.

The classical formulation implicitly assumes that the marginals are expressed
in compatible coordinates. In many comparison and matching problems, however,
the individual measures are only known up to transformations of the ambient
space. A simple example is a collection of distributions representing the
same type of object in different orientations. In that situation, fixing the
coordinates beforehand separates two decisions which are naturally coupled:
how the marginals should be aligned, and how mass should subsequently be
matched between them. This leads to the question considered in this paper:
\emph{how should multi-marginal optimal transport be formulated when each
marginal is allowed an independent global transformation?} For orthogonal transformations, we consider the variational problem
\begin{equation}
\label{eq:intro-invariant-mmot}
    \mathcal T_C(\mu_1,\ldots,\mu_n)
    :=
    \inf_{Q_1,\ldots,Q_n\in O(d)}
    \inf_{\gamma\in\Pi(\mu_1,\ldots,\mu_n)}
    \int
    C(Q_1x_1,\ldots,Q_nx_n)\,d\gamma(x).
\end{equation}
The transformations in \eqref{eq:intro-invariant-mmot} are global: one
orthogonal map is chosen for each marginal and is shared by all points in
that marginal. This is different from replacing \(C\) by a pointwise
group-quotient cost, where the transformation could vary from one transported
tuple to another. One of the structural questions below is precisely how
these two operations are related.

\subsection{Connection to the literature} Several existing transport constructions address coordinate ambiguity from different perspectives. Gromov--Wasserstein transport removes the need for a common ambient coordinate system by comparing intrinsic pairwise geometry \cite{memoli2011gromov}, and multi-marginal extensions of this construction have subsequently been developed \cite{beier2023multi}. In contrast, extrinsic alignment models retain the ambient geometry and optimize explicitly over transformations. This includes Procrustes--Wasserstein type problems in the two-marginal setting \cite{toukam2026dynamical,grave2019unsupervised,adamo2025depth}. For discrete measures, Lian et al.~\cite[Section~3]{lian2020unsupervised} formulated joint orthogonal alignment within MMOT and related the quadratic case to a Wasserstein barycenter problem.  Closer to the present setting, recent work on Wasserstein-type metrics for mixture models considers probability measures invariant under finite or compact group actions and introduces a symmetric multi-marginal problem associated with a pairwise barycentric cost \cite{dusson2026wasserstein}. This provides a natural static construction for
that class of models. Here we take a different starting point: the cost \(C\) in \eqref{eq:intro-invariant-mmot} is not restricted to have a barycentric or pairwise form, and the transformations act directly on the marginals before a general multi-marginal coupling is optimized.

A second question is whether \eqref{eq:intro-invariant-mmot} admits a dynamical formulation. For classical MMOT, dynamical representations have recently been developed in two distinct settings. Krannich proposed a Benamou--Brenier formulation for the multi-marginal optimal transport problem with infimal-convolution cost \cite{krannich2025benamou} , while Pass and Shenfeld introduced a dynamical representation of MMOT in which a probability measure on the product space evolves from a reference coupling \(p\) toward a terminal coupling having the prescribed marginals \cite{pass2025dynamical}. 

\subsection{Contribution}
We characterize when the pointwise quotient relaxation is exact for global alignment. For convex costs in the Pass--Shenfeld setting, we prove that the static and moving-frame problems over $SO(d)^n$ have the same value and show how minimizers pass between them. A finite minimization over reflection branches gives the full $O(d)^n$ value. For quadratic barycentric costs, we obtain a Procrustes--Wasserstein barycenter representation and solve the Gaussian case explicitly, including a joint optimal coupling and the barycenter covariance. Using fixed-endpoint Lagrangian actions, we derive an intrinsic dynamical formulation on complete Riemannian manifolds and extend it to isometric Lie-group actions. Finally, we illustrate the formulation with a finite-volume primal--dual scheme comparing fixed and updated rotations for three disk-supported planar marginals.


\section{Static invariant multi-marginal optimal transport}
\label{sec:static-invariant}

We begin with the static problem. The aim of this section is to isolate the
variational structure created by allowing one global orthogonal transformation
for each marginal. At this stage, no convexity of the cost is required. The
stronger assumptions needed for the dynamical formulation will only be
introduced in Section~\ref{sec:dynamic-orthogonal}.

Throughout the section, let \(n\geq 2\) and let
\(\mu_1,\ldots,\mu_n\in\mathcal P(\mathbb R^d)\). We write
\(\Pi(\mu_1,\ldots,\mu_n)\) for the set of their joint couplings \cite{pass2015multi} and set
\[
    G:=O(d)^n.
\]
For \(Q=(Q_1,\ldots,Q_n)\in G\) and
\(x=(x_1,\ldots,x_n)\in(\mathbb R^d)^n\), we use the componentwise action
\(Qx=(Q_1x_1,\ldots,Q_nx_n)\).

Let
\(C:(\mathbb R^d)^n\to\mathbb R\cup\{+\infty\}\) be Borel measurable and bounded from below.
The orthogonally invariant multi-marginal transport value is defined by
\begin{equation}
\label{eq:static-invariant-value}
    \mathcal T_C(\mu_1,\ldots,\mu_n)
    :=
    \inf_{Q\in O(d)^n}
    \inf_{\gamma\in\Pi(\mu_1,\ldots,\mu_n)}
    \int C(Q_1x_1,\ldots,Q_nx_n)\,d\gamma(x).
\end{equation}
For \(Q_1=\cdots=Q_n=I\), \eqref{eq:static-invariant-value} reduces to the usual multi-marginal Kantorovich problem. The additional minimization over
\(O(d)^n\) therefore selects, simultaneously with the coupling, a collection
of coordinates in which the multi-marginal cost is evaluated.

\subsection{Transformed-marginal formulation}
\label{sec:transformed-marginals}

The group action in \eqref{eq:static-invariant-value} may equivalently be
transferred from the cost to the marginals. Although elementary, this
observation will be important in the dynamical formulation.

\begin{proposition}[Action on the cost versus action on the marginals]
\label{prop:transformed-marginals}
For every \(Q=(Q_1,\ldots,Q_n)\in O(d)^n\),
\begin{align}
    &\inf_{\gamma\in\Pi(\mu_1,\ldots,\mu_n)}
    \int C(Q_1x_1,\ldots,Q_nx_n)\,d\gamma(x)
    =
    \inf_{\eta\in
        \Pi((Q_1)_\#\mu_1,\ldots,(Q_n)_\#\mu_n)}
    \int C(y_1,\ldots,y_n)\,d\eta(y).
    \label{eq:transformed-marginal-identity}
\end{align}
Consequently,
\[
    \mathcal T_C(\mu_1,\ldots,\mu_n)
    =
    \inf_{Q\in O(d)^n}
    \inf_{\eta\in
        \Pi((Q_1)_\#\mu_1,\ldots,(Q_n)_\#\mu_n)}
    \int C\,d\eta .
\]
\end{proposition}

\begin{proof}
Fix \(Q\in O(d)^n\) and let
\(T_Q:(\mathbb R^d)^n\to(\mathbb R^d)^n\) be defined by
\(T_Q(x_1,\ldots,x_n)=(Q_1x_1,\ldots,Q_nx_n)\).
If \(\gamma\in\Pi(\mu_1,\ldots,\mu_n)\) and
\(\eta=(T_Q)_\#\gamma\), then the \(i\)-th marginal of \(\eta\) is
\((Q_i)_\#\mu_i\). Moreover, by the definition of pushforward,
\[
    \int C(y)\,d\eta(y)
    =
    \int C(T_Qx)\,d\gamma(x).
\]
This gives one inequality in
\eqref{eq:transformed-marginal-identity}.

Conversely, \(T_Q\) is a Borel bijection with inverse
\(T_{Q^{-1}}\), where
\(Q^{-1}=(Q_1^{-1},\ldots,Q_n^{-1})\). Hence every
\(\eta\in\Pi((Q_1)_\#\mu_1,\ldots,(Q_n)_\#\mu_n)\) can be written as
\(\eta=(T_Q)_\#\gamma\), with
\(\gamma=(T_{Q^{-1}})_\#\eta\in\Pi(\mu_1,\ldots,\mu_n)\).
The same change of variables then gives equality of the two costs.
Taking infima proves the claim.
\end{proof}

Proposition~\ref{prop:transformed-marginals} shows that the invariant
problem can be viewed as a family of classical MMOT problems indexed by the
compact parameter space \(O(d)^n\). This point of view will be used
repeatedly below.

\subsection{Existence of optimal alignments}
\label{sec:static-existence}

We next establish well-posedness of the joint optimization over couplings
and transformations. The assumptions are the standard ones for the direct
method.

\begin{theorem}[Existence]
\label{thm:static-existence}
Assume that
\(C:(\mathbb R^d)^n\to\mathbb R\cup\{+\infty\}\) is lower
semicontinuous and bounded from below. Then there exist
\(Q^\ast\in O(d)^n\) and
\(\gamma^\ast\in\Pi(\mu_1,\ldots,\mu_n)\) such that
\[
    \mathcal T_C(\mu_1,\ldots,\mu_n)
    =
    \int
    C(Q_1^\ast x_1,\ldots,Q_n^\ast x_n)\,d\gamma^\ast(x).
\]
The equality is understood in the extended real sense; in particular, if
the value is finite, \((Q^\ast,\gamma^\ast)\) is a finite-cost minimizer.
\end{theorem}

\begin{proof} If \(\mathcal T_C(\mu_1,\ldots,\mu_n)=+\infty\), then every admissible pair has infinite cost and the conclusion is immediate. We may therefore assume that \(\mathcal T_C(\mu_1,\ldots,\mu_n)<+\infty\).
Let \((Q^j,\gamma^j)_{j\geq1}\) be a minimizing sequence. Since \(O(d)^n\) is compact, after extraction we may assume that \(Q^j\to Q^\ast\) for some \(Q^\ast\in O(d)^n\). By tightness of the fixed-marginal coupling set, \(\Pi(\mu_1,\ldots,\mu_n)\) is weakly compact; see, e.g., \cite{santambrogio2015optimal}. Indeed, given \(\varepsilon>0\), choose compact sets \(K_i\subset\mathbb R^d\) satisfying
\(\mu_i(K_i)\geq1-\varepsilon/n\). Then every \(\gamma\in\Pi(\mu_1,\ldots,\mu_n)\) satisfies
\[  \gamma(K_1\times\cdots\times K_n)  \geq 1-\varepsilon. \] By Prokhorov's theorem \cite[Theorem 6.1]{billingsley1999convergence}, \((\gamma^j)\) has a weakly convergent subsequence,
again denoted by \((\gamma^j)\), with limit \(\gamma^\ast\).
Since the marginal maps are continuous under weak convergence,
\(\gamma^\ast\in\Pi(\mu_1,\ldots,\mu_n)\). It remains to pass to the limit in the cost. Consider the function
\[
    F:O(d)^n\times(\mathbb R^d)^n
    \longrightarrow \mathbb R\cup\{+\infty\},
    \qquad
    F(Q,x):=C(Qx).
\]
The group action \((Q,x)\mapsto Qx\) is continuous, and \(C\) is lower
semicontinuous; hence \(F\) is lower semicontinuous and bounded from below.

Define probability measures on
\(O(d)^n\times(\mathbb R^d)^n\) by
\(\lambda^j:=\delta_{Q^j}\otimes\gamma^j\) and
\(\lambda^\ast:=\delta_{Q^\ast}\otimes\gamma^\ast\).
The convergences \(Q^j\to Q^\ast\) and
\(\gamma^j\rightharpoonup\gamma^\ast\) imply
\(\lambda^j\rightharpoonup\lambda^\ast\). Therefore, the Portmanteau
theorem \cite[Theorem 2.1]{billingsley1999convergence} gives
\[
    \int F\,d\lambda^\ast
    \leq
    \liminf_{j\to\infty}\int F\,d\lambda^j.
\]
Equivalently,
\[
    \int C(Q^\ast x)\,d\gamma^\ast(x)
    \leq
    \liminf_{j\to\infty}
    \int C(Q^j x)\,d\gamma^j(x)
    =
    \mathcal T_C(\mu_1,\ldots,\mu_n).
\]
The reverse inequality follows from the definition of
\(\mathcal T_C\), since \((Q^\ast,\gamma^\ast)\) is admissible. Hence
equality holds.
\end{proof}

The proof makes clear the role of compactness of the orthogonal group. For
noncompact transformation groups, such as the full Euclidean group when
translations are unrestricted, existence of an optimal alignment requires
additional coercivity or normalization assumptions.

\subsection{Diagonal symmetry and gauge fixing}
\label{sec:static-gauge}

For many multi-marginal costs, a common rotation of all variables does not
change the value of the cost. In that case the \(n\) alignment variables in
\eqref{eq:static-invariant-value} contain a natural redundancy.

\begin{assumption}[Diagonal orthogonal invariance]
\label{ass:diagonal-invariance}
The cost \(C\) satisfies
\[
    C(Rx_1,\ldots,Rx_n)=C(x_1,\ldots,x_n)
    \qquad
    \text{for every }R\in O(d)
\]
and every \(x=(x_1,\ldots,x_n)\in(\mathbb R^d)^n\).
\end{assumption}

\begin{proposition}[Diagonal gauge symmetry]
\label{prop:diagonal-gauge}
Suppose Assumption~\ref{ass:diagonal-invariance} holds. For every
\(R\in O(d)\), \(Q=(Q_1,\ldots,Q_n)\in O(d)^n\), and
\(\gamma\in\Pi(\mu_1,\ldots,\mu_n)\),
\[
    \int C(RQ_1x_1,\ldots,RQ_nx_n)\,d\gamma
    =
    \int C(Q_1x_1,\ldots,Q_nx_n)\,d\gamma.
\]
Consequently, one alignment variable may be fixed without changing the
invariant value. More precisely,
\begin{align}
    \mathcal T_C(\mu_1,\ldots,\mu_n)
    &=
    \inf_{Q_2,\ldots,Q_n\in O(d)}
    \inf_{\gamma\in\Pi(\mu_1,\ldots,\mu_n)}
    \notag\\[-0.2cm]
    &\qquad
    \int
    C(x_1,Q_2x_2,\ldots,Q_nx_n)\,d\gamma(x).
    \label{eq:gauge-fixed-static}
\end{align}
\end{proposition}

\begin{proof}
The first identity follows immediately from diagonal invariance:
\[
    C(RQ_1x_1,\ldots,RQ_nx_n)
    =
    C(Q_1x_1,\ldots,Q_nx_n).
\]
To obtain \eqref{eq:gauge-fixed-static}, start with an arbitrary
\(Q=(Q_1,\ldots,Q_n)\) and choose \(R=Q_1^{-1}\). The transformed tuple
\[
    (RQ_1,\ldots,RQ_n)
    =
    (I,Q_1^{-1}Q_2,\ldots,Q_1^{-1}Q_n)
\]
has the same cost for every coupling. Hence every admissible configuration
has an equivalent representative satisfying \(Q_1=I\). Conversely, every
configuration satisfying \(Q_1=I\) is already admissible for the original
problem, so the two infima coincide.
\end{proof}

Thus, under diagonal invariance, the relevant quantities are the relative
orientations between the marginals rather than their common orientation.
Equivalently, the alignment variables are naturally defined only modulo the
diagonal left action of \(O(d)\).

\subsection{Global alignment versus pointwise quotient relaxation}
\label{sec:global-pointwise}
Pointwise minimization over a symmetry group naturally leads to quotient costs. Here we emphasize the distinction between this pointwise construction and the global alignment variables in
\eqref{eq:static-invariant-value}. There are two distinct ways in which a group action may be incorporated
into a transport cost. In \eqref{eq:static-invariant-value}, the
transformations are chosen globally: one tuple \(Q\in O(d)^n\) must work
simultaneously for the whole coupling. A different construction is obtained
by minimizing the cost over the transformations separately at every point
\(x=(x_1,\ldots,x_n)\). The latter generally defines a relaxation of the
global problem.

We formulate the comparison in a slightly more general setting. Let \(H\) be a compact metrizable group acting continuously on a Polish space \(Y\), and let $\mu_1,\ldots,\mu_n\in\mathcal P(Y)$. The orthogonal setting above corresponds to \(H=O(d)\) and \(Y=\mathbb R^d\). Let
\(c:Y^n\to\mathbb R\cup\{+\infty\}\) be lower semicontinuous and bounded
from below. We write \(hx\) for the action of \(h\in H\) on \(x\in Y\). For \(h=(h_1,\ldots,h_n)\in H^n\), set
\[
    c_h(x_1,\ldots,x_n)
    :=
    c(h_1x_1,\ldots,h_nx_n),
\]
and define the global invariant value $\mathcal T^{\mathrm{glob}}_c := \inf_{h\in H^n}  \inf_{\gamma\in\Pi(\mu_1,\ldots,\mu_n)} \int c_h\,d\gamma$ together with the relaxed transport problem $\mathcal T^{\mathrm{pt}}_c := \inf_{\gamma\in\Pi(\mu_1,\ldots,\mu_n)} \int c_H\,d\gamma$.
The corresponding pointwise quotient cost is
\[
    c_H(x):=\min_{h\in H^n}c_h(x).
\]
The minimum defining \(c_H\) is attained for every \(x\). Indeed, for fixed
\(x\), the map \(h\mapsto c_h(x)\) is lower semicontinuous on the compact
space \(H^n\). Moreover, \(c_H\) is lower semicontinuous. To prove lower semicontinuity, let \(x^j\to x\) and choose a subsequence, not relabeled, such that $\lim_{j\to\infty}c_H(x^j) =\liminf_{k\to\infty}c_H(x^k)$. For each \(j\), choose \(h^j\in H^n\) satisfying $c_H(x^j)=c_{h^j}(x^j)$. By compactness of \(H^n\), after extracting a further subsequence we may assume that \(h^j\to h\in H^n\). Joint lower semicontinuity gives \[ \liminf_{j\to\infty}c_H(x^j) =\liminf_{j\to\infty}c_{h^j}(x^j)
\geq c_h(x) \geq c_H(x). \]
Hence the relaxed transport problem $\mathcal T^{\mathrm{pt}}_c $ admits a minimizer under the present assumptions.

\begin{theorem}[Global alignment and pointwise relaxation]
\label{thm:global-pointwise}
Under the assumptions above, $\mathcal T^{\mathrm{pt}}_c \leq \mathcal T^{\mathrm{glob}}_c$. If $ \mathcal T^{\mathrm{glob}}_c<\infty $, then equality holds if and only if there exist \(\gamma^\ast\in\operatorname{Opt}(\mathcal T^{\mathrm{pt}}_c)\) and a single \(h^\ast\in H^n\) such that
\[
    h^\ast\in
    \operatorname*{Argmin}_{h\in H^n}c_h(x)
    \qquad
    \text{for }\gamma^\ast\text{-a.e. }x.
\]
\end{theorem}

\begin{proof}
Since \(c_H(x)\leq c_h(x)\) for every \(h\in H^n\) and every \(x\),
integration against any coupling \(\gamma\) gives
\(\int c_H\,d\gamma\leq\int c_h\,d\gamma\). Taking first the infimum over
\(\gamma\) and then over \(h\) yields
\(\mathcal T^{\mathrm{pt}}_c\leq \mathcal T^{\mathrm{glob}}_c\). Suppose now that there exist
\(\gamma^\ast\in\operatorname{Opt}(\mathcal T^{\mathrm{pt}}_c)\) and
\(h^\ast\in H^n\) satisfying
\(c_{h^\ast}=c_H\) \(\gamma^\ast\)-a.e. Then
\[ \mathcal T^{\mathrm{glob}}_c  \leq   \int c_{h^\ast}\,d\gamma^\ast =
    \int c_H\,d\gamma^\ast = \mathcal T^{\mathrm{pt}}_c.
\]
Together with the preceding inequality this gives equality.\\
Conversely, assume
\(\mathcal T^{\mathrm{pt}}_c=
\mathcal T^{\mathrm{glob}}_c\).
By the same compactness argument as in
Theorem~\ref{thm:static-existence}, the global problem admits an optimal
pair \((h^\ast,\gamma^\ast)\). Since
\(c_H\leq c_{h^\ast}\), we have
\[
    \mathcal T^{\mathrm{pt}}_c
    \leq
    \int c_H\,d\gamma^\ast
    \leq
    \int c_{h^\ast}\,d\gamma^\ast
    =
    \mathcal T^{\mathrm{glob}}_c.
\]
Under the assumed equality of the endpoint values, both inequalities are
equalities. It follows first that
\(\gamma^\ast\in\operatorname{Opt}(\mathcal T^{\mathrm{pt}}_c)\), and
second that
\[
    \int\bigl(c_{h^\ast}-c_H\bigr)\,d\gamma^\ast=0.
\]
The integrand is nonnegative; hence
\(c_{h^\ast}(x)=c_H(x)\) for \(\gamma^\ast\)-almost every \(x\). This is
equivalent to the claimed pointwise minimizing property of \(h^\ast\).
\end{proof}
\medskip
\noindent\textbf{Example (Strict inequality).}
Let $Y=\mathbb R^2$, $H=SO(2)$, and $c(x_1,x_2)=|x_1-x_2|^2$.
With $e_1=(1,0)$, set
\[
    \mu_1=\delta_{e_1},
    \qquad
    \mu_2=\tfrac12(\delta_{e_1}+\delta_{-e_1}).
\]
The only coupling is $\gamma=\mu_1\otimes\mu_2$. Since rotation by
$\pi$ sends $-e_1$ to $e_1$, the pointwise cost $c_H$ vanishes at
both points in the support of $\gamma$. Thus $\mathcal T_c^{\mathrm{pt}}=0$. For any fixed $h=(h_1,h_2)\in H^2$, the parallelogram identity gives
\[
    \int c_h\,d\gamma
    =\tfrac12|h_1e_1-h_2e_1|^2
     +\tfrac12|h_1e_1+h_2e_1|^2
    =2.
\]
Consequently, $\mathcal T_c^{\mathrm{pt}}=0<2=\mathcal T_c^{\mathrm{glob}}$.

\section{Dynamical formulation with orthogonal invariance}
\label{sec:dynamic-orthogonal}
 Throughout this section, we identify \((\mathbb R^d)^n\) with \(\mathbb R^{nd}\). We denote by \(C\) the static multi-marginal cost and by \(L\) the Lagrangian entering the dynamical action. Furthermore, we denote by \(\mathcal T_C^{SO}\) the value obtained from \eqref{eq:static-invariant-value} by replacing \(O(d)^n\) with \(SO(d)^n\).

\subsection{The Pass-Shenfeld dynamical formulation of MMOT} \label{sec:passshentheory}We briefly recall the dynamical class introduced by Pass--Shenfeld, in the
notation used here. Let \(X=\Omega^n\) with \(\Omega\subset\mathbb R^d\) compact, convex. Let \(p\in\mathcal P(X)\), and \(\mu_1,\ldots,\mu_n\in\mathcal P(\Omega)\). Let \(L:\mathbb R^{nd}\to\mathbb R\) be a convex Lagrangian
depending only on the velocity. For \(z,x\in X\), define
the associated fixed-endpoint action by
\[
    \mathcal A_L(z,x)
    :=
    \inf_{\substack{\Gamma\in AC([0,1];X)\\
                    \Gamma_0=z,\;\Gamma_1=x}}
    \int_0^1 L(\dot\Gamma_t)\,dt.
\]
By Jensen's inequality, every admissible curve satisfies
\[
    \int_0^1 L(\dot\Gamma_t)\,dt
    \geq
    L\left(\int_0^1\dot\Gamma_t\,dt\right)
    =
    L(x-z).
\]
Since \(X\) is convex, the straight-line interpolation
\(\Gamma_t^\ast=(1-t)z+tx\) is admissible and satisfies
\(\dot\Gamma_t^\ast=x-z\). Consequently, $\int_0^1 L(\dot\Gamma_t^\ast)\,dt=L(x-z)$,
and hence $\mathcal A_L(z,x)=L(x-z)$.
If, in addition, \(L\) is \(p\)-translation-invariant, namely
\begin{equation}
    \label{eq:ptranslationinvariantpassshen}
    L(x-z)=L(x)
    \qquad
    \text{for every }x\in X
    \text{ and for }p\text{-a.e. }z\in X,
\end{equation}
then the fixed-endpoint action is independent of the initial
point for \(p\)-a.e. \(z\), and the induced static cost is
\[
    C(x):=L(x),\qquad x\in X.
\]
This explains the identification of the static cost with the
Lagrangian in the Euclidean formulation of Pass--Shenfeld.
We nevertheless retain the distinction between \(C\) and \(L\)
according to their respective roles. Following \cite[Definition~2.2]{pass2025dynamical}, we denote by
\(\mathcal C(p;\mu_1,\ldots,\mu_n)\) the set of pairs
\[
    (\pi,m)\in
    C([0,1];\mathcal P(X))
    \times
    \mathcal M([0,1]\times X;\mathbb R^{nd})
\]
such that \(m_t\ll\pi_t\) for a.e. $t\in[0,1]$, for some \(q>1\),
\[
    \int_0^1\int_X
    \left|
        \frac{dm_t}{d\pi_t}(x)
    \right|^q
    d\pi_t(x)\,dt<+\infty,
\]
and $\partial_t\pi+\nabla_x\cdot m=0$ in the weak sense, with
\(\pi_0=p\) and terminal marginal constraints \((P_i)_\#\pi_1=\mu_i\), \(i=1,\ldots,n\). Here $\pi_t$ is the joint law at time $t$, and $m(dt,dx)=m_t(dx)\,dt$, where $(m_t)$ is a Borel family of finite $\mathbb R^{nd}$-valued momentum measures on $X$. The norm $|\cdot|$ is the Euclidean norm on $\mathbb R^{nd}$. For such a pair, the Pass--Shenfeld action is \[ \mathcal{B}(\pi,m):=  \int_0^1\int_X L\!\left(  \frac{dm_t}{d\pi_t}(x)   \right)  d\pi_t(x)\,dt.\] Under the above assumptions, the main dynamic--static
equivalence of Pass--Shenfeld states that
\[ \min_{\gamma\in\Pi(\mu_1,\ldots,\mu_n)} \int_X C(x)\,d\gamma(x) = \min_{(\pi,m)\in\mathcal C(p;\mu_1,\ldots,\mu_n)}  \mathcal{B}(\pi,m);\] see \cite[Theorem~2.3]{pass2025dynamical}.

\subsection{Invariant admissible curves and model formulation}\label{sec:SOdynamictostaticmmot}Let \(\Omega\subset\mathbb R^d\) be compact, convex, and invariant under \(SO(d)\), and set \(X:=\Omega^n\). Let \(p\in\mathcal P(X)\) and \(\mu_1,\ldots,\mu_n\in\mathcal P(\Omega)\). Throughout this subsection, the Lagrangian \(L:\mathbb R^{nd}\to\mathbb R\) is assumed to be convex and \(p\)-translation-invariant in the sense of \eqref{eq:ptranslationinvariantpassshen}, and \(C=L|_X\) denotes the induced static cost.
\\For \(i=1,\ldots,n\), let
\(Q_i\in C^1([0,1];SO(d))\) satisfy \(Q_i(0)=I\), and define
\[
    A_i(t):=\dot Q_i(t)Q_i(t)^{-1}\in\mathfrak{so}(d)
\]
for a.e.\ \(t\in[0,1]\). We use the block-diagonal notation
\[
    Q_t:=\operatorname{diag}(Q_1(t),\ldots,Q_n(t)),
    \qquad
    A_t:=\operatorname{diag}(A_1(t),\ldots,A_n(t)).
\]
Thus \(Q_t\) acts componentwise on \(X\), and
\(\dot Q_t=A_tQ_t\). Since \(\Omega\) is rotationally invariant,
\(Q_tX=X\) for every \(t\). We denote by
\(\mathcal C_{SO}(p;\mu_1,\ldots,\mu_n)\) the collection of triples
\((\pi,m,Q)\) with
\[
    \pi\in C([0,1];\mathcal P(X)),
    \quad
    m\in\mathcal M([0,1]\times X;\mathbb R^{nd}) \quad Q=(Q_1,\ldots,Q_n),\text{ with }
Q_i\in C^1([0,1];SO(d)),\qquad Q_i(0)=I,
\]
such that \(m_t\ll\pi_t\) for a.e. $t\in [0,1]$, and, for some \(q>1\),
\[
    \int_0^1\int_X
    \left|
        \frac{dm_t}{d\pi_t}(x)
    \right|^q
    d\pi_t(x)\,dt
    <+\infty.
\]
The curve satisfies the modified continuity equation $\partial_t\pi+    \nabla_x\cdot\bigl(m+(A_tx)\pi\bigr)=0$ with initial condition \(\pi_0=p\) and terminal marginal constraints $(P_i)_\#\pi_1=\mu_i, \qquad i=1,\ldots,n.$ More precisely, the continuity equation is understood weakly: for every
\(\eta\in C^1([0,1]\times X)\),
\begin{align}
    &\int_0^1\int_X \partial_t\eta(t,x)\,d\pi_t(x)\,dt
    +\int_0^1\int_X
        \left\langle
            \nabla_x\eta(t,x),
            \frac{dm_t}{d\pi_t}(x)+A_tx
        \right\rangle
        d\pi_t(x)\,dt
    \notag\\
    &\hspace{3cm}
    =
    \int_X\eta(1,x)\,d\pi_1(x)
    -
    \int_X\eta(0,x)\,dp(x).
    \label{eq:weak-invariant-continuity}
\end{align}

If \(m_t=v_t\pi_t\), then \(v_t\) is the residual transport velocity in
the ambient coordinates, while \(A_tx\) is the velocity generated by the
moving orthogonal frame. Since \(v_t\) is expressed in the ambient frame,
its representation in the moving coordinates is \(Q_t^{-1}v_t\). This leads to the following invariant dynamical problem:
\begin{equation}
    \mathcal B_{SO}(p;\mu_1,\ldots,\mu_n)
    :=
    \inf_{(\pi,m,Q)\in
        \mathcal C_{SO}(p;\mu_1,\ldots,\mu_n)}
    \int_0^1\int_X
    L\!\left(
        Q_t^{-1}\frac{dm_t}{d\pi_t}(x)
    \right)
    d\pi_t(x)\,dt.
    \label{eq:SO-dynamic-value}
\end{equation}
The following moving-frame reduction is the multi-marginal analogue of the
pullback argument used in \cite[Section 2.3]{toukam2026dynamical} for the dynamical
Procrustes--Wasserstein problem. In that two-marginal setting the argument is
combined with the quadratic Benamou--Brenier action; here it is applied to
flows of couplings and to the general convex Lagrangian appearing in the
Pass--Shenfeld theory; see \cite[Section 2]{pass2025dynamical}.

\begin{lemma}[Moving-frame reduction]
\label{lem:SO-moving-frame}
Let
\((\pi,m,Q)\in
\mathcal C_{SO}(p;\mu_1,\ldots,\mu_n)\),
and write \(m_t=v_t\pi_t\). Define
\[
    \widetilde\pi_t:=(Q_t^{-1})_\#\pi_t,
    \qquad
    \widetilde v_t(y)
    :=
    Q_t^{-1}v_t(Q_ty),
\]
and set
\(\widetilde m_t:=\widetilde v_t\,\widetilde\pi_t\).
Then \((\widetilde\pi,\widetilde m)\) belongs to the admissible class
of Pass--Shenfeld with initial measure \(p\) and terminal marginals
\[
    \widetilde\mu_i
    :=
    (Q_i(1)^{-1})_\#\mu_i,
    \qquad i=1,\ldots,n.
\]
Moreover, the moving-frame transformation preserves the action:
\begin{equation}
    \int_0^1\int_X
    L\!\left(
        Q_t^{-1}\frac{dm_t}{d\pi_t}
    \right)
    d\pi_t\,dt
    =
    \int_0^1\int_X
    L\!\left(
        \frac{d\widetilde m_t}
             {d\widetilde\pi_t}
    \right)
    d\widetilde\pi_t\,dt.
    \label{eq:SO-action-preservation}
\end{equation}
\end{lemma}

\begin{proof}
Since \(Q_0=I\), we immediately have
\(\widetilde\pi_0=p\). At the final time, the componentwise structure of
\(Q_1\) gives
\[
    (P_i)_\#\widetilde\pi_1
    =
    (Q_i(1)^{-1})_\#(P_i)_\#\pi_1
    =
    (Q_i(1)^{-1})_\#\mu_i.
\]
The transformed curve therefore has the claimed endpoint constraints. We next verify the continuity equation. Let
\(\varphi\in C^1([0,1]\times X)\), and introduce the test function
\[
    \eta(t,x):=\varphi(t,Q_t^{-1}x).
\]
Writing \(x=Q_ty\), we have
\(\eta(t,Q_ty)=\varphi(t,y)\). Differentiating with respect to time yields
\[ \partial_t\eta(t,Q_ty) + \nabla_x\eta(t,Q_ty)\cdot\dot Q_ty = \partial_t\varphi(t,y).
\]
Since \(\dot Q_t=A_tQ_t\), this becomes $ \partial_t\eta(t,Q_ty) = \partial_t\varphi(t,y) - \nabla_x\eta(t,Q_ty)\cdot A_tQ_ty$. Moreover, \(\nabla_x\eta(t,Q_ty)=Q_t^{-T}\nabla_y\varphi(t,y)\). 
Thus, the term arising from the time derivative cancels exactly with the contribution of \(A_tx\) in the modified continuity equation \eqref{eq:weak-invariant-continuity}.
Using
\(\pi_t=(Q_t)_\#\widetilde\pi_t\), the remaining identity becomes
\[
    \int_0^1\int_X
    \left[
        \partial_t\varphi(t,y)
        +
        \nabla_y\varphi(t,y)\cdot
        \widetilde v_t(y)
    \right]
    d\widetilde\pi_t(y)\,dt
    =
    \int_X\varphi(1,y)\,d\widetilde\pi_1(y)
    -
    \int_X\varphi(0,y)\,dp(y).
\]
This is precisely the weak continuity equation $\partial_t\widetilde\pi+\nabla_y\cdot\widetilde m=0$. The integrability condition is preserved as well. Indeed, each \(Q_t\)
is orthogonal, and hence
\[
    |\widetilde v_t(y)|
    =
    |Q_t^{-1}v_t(Q_ty)|
    =
    |v_t(Q_ty)|.
\]
A change of variables therefore shows that
\[
    \int_0^1\int_X
    |\widetilde v_t|^q\,d\widetilde\pi_t\,dt
    =
    \int_0^1\int_X
    |v_t|^q\,d\pi_t\,dt
    <+\infty.
\]
Thus \((\widetilde\pi,\widetilde m)\) is an admissible
Pass--Shenfeld flow. Finally, the identity defining \(\widetilde v_t\) gives
\(Q_t^{-1}v_t(Q_ty)=\widetilde v_t(y)\). Hence
\[
    \int_X
    L\!\left(Q_t^{-1}v_t(x)\right)d\pi_t(x)
    =
    \int_X
    L\!\left(\widetilde v_t(y)\right)
    d\widetilde\pi_t(y)
\]
for a.e.\ \(t\). Integrating in time proves
\eqref{eq:SO-action-preservation}.
\end{proof} For \(\nu_1,\ldots,\nu_n\in\mathcal P(\Omega)\), let
\[
    \mathsf{MMOT}_C(\nu_1,\ldots,\nu_n)
    :=
    \min_{\gamma\in\Pi(\nu_1,\ldots,\nu_n)}
    \int_X C(x)\,d\gamma(x)
\]
denote the classical static multi-marginal value associated with \(C\).
The minimum exists under the present assumptions. We can now identify the
invariant dynamical problem with the static invariant problem.

\begin{theorem}[Dynamic--static equivalence for $SO(d)^n$ alignment]
\label{thm:SO-dynamic-static}
Let \(\Omega\subset\mathbb R^d\) be compact, convex, and invariant under \(SO(d)\). Let \(p\in\mathcal P(\Omega^n)\), and let \(L:\mathbb R^{nd}\to\mathbb R\) be a convex, \(p\)-translation-invariant Lagrangian, and let \(C=L|_X\) be the induced static cost. Then
\begin{equation}
    \mathcal B_{SO}(p;\mu_1,\ldots,\mu_n)
    =
    \inf_{Q_1,\ldots,Q_n\in SO(d)}
    \mathsf{MMOT}_C
    \bigl(
        (Q_1)_\#\mu_1,\ldots,(Q_n)_\#\mu_n
    \bigr).
    \label{eq:SO-static-transformed}
\end{equation}
Equivalently,
\begin{align}
    \mathcal B_{SO}(p;\mu_1,\ldots,\mu_n)
    &=
    \inf_{Q_1,\ldots,Q_n\in SO(d)}
    \inf_{\gamma\in\Pi(\mu_1,\ldots,\mu_n)}
    \int_X
    C(Q_1x_1,\ldots,Q_nx_n)\,d\gamma(x).
    \label{eq:SO-static-original}
\end{align}
Both minima are attained. If $(\pi,m,Q)$ minimizes the dynamical
problem, then $((Q_i(1)^{-1})_{i=1}^n,\pi_1)$ minimizes the static
problem in \eqref{eq:SO-static-original}. Conversely, every optimal
static pair $(R,\gamma)$ admits a dynamical minimizer with
$\pi_1=\gamma$ and $Q_i(1)=R_i^{-1}$ for each $i$.
\end{theorem}

\begin{proof}
We first prove the inequality ``\(\geq\)''. Let
\((\pi,m,Q)\in
\mathcal C_{SO}(p;\mu_1,\ldots,\mu_n)\).
By Lemma~\ref{lem:SO-moving-frame},
\((\widetilde\pi,\widetilde m)\) is an admissible
Pass--Shenfeld flow with terminal marginals
\[
    (Q_1(1)^{-1})_\#\mu_1,\ldots,
    (Q_n(1)^{-1})_\#\mu_n,
\]
and its action coincides with the invariant action of
\((\pi,m,Q)\). Applying \cite[Theorem~2.3]{pass2025dynamical} gives
\[ \int_0^1\int_X  L\!\left( Q_t^{-1}\frac{dm_t}{d\pi_t} \right)  d\pi_t\,dt  \geq  \mathsf{MMOT}_C    \bigl(  (Q_1(1)^{-1})_\#\mu_1,\ldots,  (Q_n(1)^{-1})_\#\mu_n \bigr).\]
Taking the infimum over all admissible triples yields
\[
    \mathcal B_{SO}(p;\mu_1,\ldots,\mu_n)
    \geq
    \inf_{Q_1,\ldots,Q_n\in SO(d)}
    \mathsf{MMOT}_C
    \bigl(
        (Q_1^{-1})_\#\mu_1,\ldots,
        (Q_n^{-1})_\#\mu_n
    \bigr).
\]
Since inversion is a bijection of \(SO(d)\), the right-hand side is
exactly the right-hand side of
\eqref{eq:SO-static-transformed}.

For the converse inequality, fix
\(Q_1,\ldots,Q_n\in SO(d)\). Since \(SO(d)\) is path connected, for each
\(i\) we may choose a smooth curve
\(Q_i(t)\in SO(d)\) satisfying
\(Q_i(0)=I\) and \(Q_i(1)=Q_i^{-1}\).
Let
\[
    \nu_i:=(Q_i)_\#\mu_i.
\]
By the Pass--Shenfeld theorem \cite[Theorem 2.3]{pass2025dynamical}, there exists an admissible flow
\((\widetilde\pi,\widetilde m)\) from \(p\) to terminal marginals \(\nu_1,\ldots,\nu_n\) whose action equals
\(\mathsf{MMOT}_C(\nu_1,\ldots,\nu_n)\). Write \(\widetilde m_t=\widetilde v_t\widetilde\pi_t\), and define
\[
    \pi_t:=(Q_t)_\#\widetilde\pi_t,
    \qquad
    v_t(x):=
    Q_t\widetilde v_t(Q_t^{-1}x),
    \qquad
    m_t:=v_t\pi_t.
\]
The inverse of the computation in
Lemma~\ref{lem:SO-moving-frame} shows that $\partial_t\pi+ \nabla_x\cdot\bigl(m+(A_tx)\pi\bigr)=0$. At \(t=0\), \(Q_0=I\), and hence \(\pi_0=p\). At the terminal time,
\(Q_i(1)=Q_i^{-1}\), so
\[ (P_i)_\#\pi_1 = (Q_i^{-1})_\#\nu_i = \mu_i.\] Thus \((\pi,m,Q)\) belongs to
\(\mathcal C_{SO}(p;\mu_1,\ldots,\mu_n)\). The same change-of-frame identity as in
Lemma~\ref{lem:SO-moving-frame} gives equality of the two actions.
Consequently,
\[
    \mathcal B_{SO}(p;\mu_1,\ldots,\mu_n)
    \leq
    \mathsf{MMOT}_C
    \bigl(
        (Q_1)_\#\mu_1,\ldots,(Q_n)_\#\mu_n
    \bigr).
\]
Taking the infimum over \(Q_1,\ldots,Q_n\in SO(d)\) proves the reverse
inequality in \eqref{eq:SO-static-transformed}.

It remains to establish
\eqref{eq:SO-static-original}. For fixed
\(Q=(Q_1,\ldots,Q_n)\), the componentwise transformation
\[
    (x_1,\ldots,x_n)
    \longmapsto
    (Q_1x_1,\ldots,Q_nx_n)
\]
maps \(\Pi(\mu_1,\ldots,\mu_n)\) bijectively onto
\(\Pi((Q_1)_\#\mu_1,\ldots,(Q_n)_\#\mu_n)\).
Therefore
\[
    \mathsf{MMOT}_C
    \bigl(
        (Q_1)_\#\mu_1,\ldots,(Q_n)_\#\mu_n
    \bigr)
    =
    \inf_{\gamma\in\Pi(\mu_1,\ldots,\mu_n)}
    \int_X
    C(Q_1x_1,\ldots,Q_nx_n)\,d\gamma(x).
\]
The minimum in \eqref{eq:SO-static-original} is attained as follows. Since \(L:\mathbb R^{nd}\to\mathbb R\) is finite-valued and convex, it is continuous. Moreover, \(X=\Omega^n\) is compact and invariant under the componentwise action of \(SO(d)^n\). Hence the induced static cost \(C=L|_X\) is continuous and bounded from below. The compactness argument of Theorem~\ref{thm:static-existence}, applied to \(SO(d)^n\) and to the  cost \(C\), therefore yields an optimal static pair \((R,\gamma)\) in \eqref{eq:SO-static-original}. For an optimal pair $(R,\gamma)$, the Pass--Shenfeld optimizer correspondence gives a minimizing flow ending at $R_\#\gamma$ by \cite[Theorem~2.3(1)]{pass2025dynamical}. The pushforward construction above, with $Q_i(1)=R_i^{-1}$, yields a dynamical minimizer with $\pi_1=\gamma$. Conversely, the lower-bound argument forces the pullback of any dynamical minimizer to minimize its fixed-angle problem. The same correspondence then gives the optimal pair $((Q_i(1)^{-1})_{i=1}^n,\pi_1)$ in \eqref{eq:SO-static-original}.
\end{proof}

A particularly useful choice of reference coupling is the Dirac mass at
the origin. In this case the compatibility condition between \(p\) and
the cost disappears.

\begin{corollary}[Arbitrary convex costs]
\label{cor:SO-delta0}
Assume \(0\in\Omega\) and let \(p=\delta_0\). Then for every convex \(L:\mathbb R^{nd}\to\mathbb R\), with induced static cost \(C=L|_X\),
\[ \mathcal B_{SO}(\delta_0;\mu_1,\ldots,\mu_n) = \inf_{Q_1,\ldots,Q_n\in SO(d)}    \inf_{\gamma\in\Pi(\mu_1,\ldots,\mu_n)} \int_X C(Q_1x_1,\ldots,Q_nx_n)\,d\gamma(x).\]
\end{corollary}

\begin{proof}
For \(p=\delta_0\), the \(p\)-translation-invariance condition is
automatic, since
\(L(x-0)=L(x)\). The conclusion therefore follows directly from
Theorem~\ref{thm:SO-dynamic-static}; see also
\cite[Corollary~2.4(i)]{pass2025dynamical}.
\end{proof}
\subsection{Dynamic--static equivalence for fully orthogonally invariant MMOT}
The continuous group paths used in Section \ref{sec:SOdynamictostaticmmot} remain in \(SO(d)\), since a
continuous path starting from the identity cannot change the sign of its
determinant. The full group \(O(d)\) can nevertheless be incorporated by
a finite minimization over its connected components providing a dynamical realization of \eqref{eq:intro-invariant-mmot}. 
\begin{proposition}[Full orthogonal invariance by reflection branches]
\label{prop:full-orthogonal}
Assume that \(\Omega\subset\mathbb R^d\) is compact, convex, and invariant under \(O(d)\) (for example, \(\Omega\) may be a closed ball centered at the origin), and set \(X=\Omega^n\). Let \(p\in\mathcal P(X)\), and let \(L:\mathbb R^{nd}\to\mathbb R\) be a convex, \(p\)-translation-invariant Lagrangian. Set \(C=L|_X\). Fix a reflection \(J\in O(d)\setminus SO(d)\) with \(J^2=I\). For \(\varepsilon=(\varepsilon_1,\ldots,\varepsilon_n)\in\{0,1\}^n\),
define $\mu_i^\varepsilon := (J^{\varepsilon_i})_\#\mu_i,  \quad i=1,\ldots,n$.  We have the following:
\begin{enumerate}
    \item The full orthogonally invariant static value satisfies
\begin{equation}
\label{eq:O-branch-decomposition}
\begin{aligned}
&\inf_{H_1,\ldots,H_n\in O(d)}
\inf_{\gamma\in\Pi(\mu_1,\ldots,\mu_n)}
\int_X C(H_1x_1,\ldots,H_nx_n)\,d\gamma(x) =
\min_{\varepsilon\in\{0,1\}^n}
\mathcal B_{SO}
\bigl(
p;\mu_1^\varepsilon,\ldots,\mu_n^\varepsilon
\bigr).
\end{aligned}
\end{equation}
Thus only  \(2^n\) \(SO(d)^n\)-branches are required.
\item If, in addition, \(C\) is diagonally orthogonally invariant, namely
\[
    C(Rx_1,\ldots,Rx_n)=C(x_1,\ldots,x_n)
    \qquad\text{for every }R\in O(d),
\]
then one reflection variable is redundant and
\begin{equation}
\label{eq:O-branch-gauge}
\begin{aligned}
&\inf_{H_1,\ldots,H_n\in O(d)}
\inf_{\gamma\in\Pi(\mu_1,\ldots,\mu_n)}
\int_X C(H_1x_1,\ldots,H_nx_n)\,d\gamma(x) =
\min_{\substack{\varepsilon\in\{0,1\}^n\\
                 \varepsilon_1=0}}
\mathcal B_{SO}
\bigl(
p;\mu_1^\varepsilon,\ldots,\mu_n^\varepsilon
\bigr).
\end{aligned}
\end{equation}
Hence in the diagonally invariant case it is sufficient to consider
\(2^{\,n-1}\) reflection branches.
\end{enumerate}
\end{proposition}

\begin{proof}
Since \(SO(d)\) is the identity component of \(O(d)\) and has index two,
the fixed reflection \(J\) gives the disjoint decomposition $O(d)=SO(d)\sqcup SO(d)J$. Consequently, every \(H_i\in O(d)\) can be written uniquely in the form
\[
    H_i=Q_iJ^{\varepsilon_i},
    \qquad
    Q_i\in SO(d),\quad
    \varepsilon_i\in\{0,1\}.
\]
Therefore the full orthogonal problem can be decomposed according to the
\(2^n\) possible choices of
\(\varepsilon=(\varepsilon_1,\ldots,\varepsilon_n)\):
\begin{align*}
&\inf_{H_1,\ldots,H_n\in O(d)}
\inf_{\gamma\in\Pi(\mu_1,\ldots,\mu_n)}
\int_X C(H_1x_1,\ldots,H_nx_n)\,d\gamma
\\
&\qquad =
\min_{\varepsilon\in\{0,1\}^n}
\inf_{Q_1,\ldots,Q_n\in SO(d)}
\inf_{\gamma\in\Pi(\mu_1,\ldots,\mu_n)}
\int_X
C(Q_1J^{\varepsilon_1}x_1,\ldots,
  Q_nJ^{\varepsilon_n}x_n)\,d\gamma .
\end{align*}

For a fixed \(\varepsilon\), the componentwise pushforward $(x_1,\ldots,x_n) \longmapsto   (J^{\varepsilon_1}x_1,\ldots,  J^{\varepsilon_n}x_n)$ maps \(\Pi(\mu_1,\ldots,\mu_n)\) bijectively onto
\(\Pi(\mu_1^\varepsilon,\ldots,\mu_n^\varepsilon)\). Hence the corresponding branch has value
\[ \inf_{Q_1,\ldots,Q_n\in SO(d)}  \inf_{\eta\in  \Pi(\mu_1^\varepsilon,\ldots,\mu_n^\varepsilon)}  \int_X  C(Q_1y_1,\ldots,Q_ny_n)\,d\eta(y). \] Since \(\Omega\) is invariant under \(O(d)\), all the reflected marginals \(\mu_i^\varepsilon\) remain supported in \(\Omega\). We may therefore
apply Theorem~\ref{thm:SO-dynamic-static} to each branch, obtaining
\[
    \inf_{Q_1,\ldots,Q_n\in SO(d)}
    \inf_{\eta\in
        \Pi(\mu_1^\varepsilon,\ldots,\mu_n^\varepsilon)}
    \int_X
    C(Q_1y_1,\ldots,Q_ny_n)\,d\eta
    =
    \mathcal B_{SO}
    \bigl(
        p;\mu_1^\varepsilon,\ldots,\mu_n^\varepsilon
    \bigr).
\]
Taking the minimum over
\(\varepsilon\in\{0,1\}^n\) proves
\eqref{eq:O-branch-decomposition}.

Assume now that \(C\) is diagonally orthogonally invariant. By the gauge
symmetry established in Proposition~\ref{prop:diagonal-gauge}, any tuple
\((H_1,\ldots,H_n)\in O(d)^n\) may be replaced, without changing the
value of the cost, by
\[
    (I,H_1^{-1}H_2,\ldots,H_1^{-1}H_n).
\]
Thus the first orthogonal transformation may be fixed to the identity.
Only the connected component of each of the remaining
\(n-1\) transformations has to be specified. Equivalently, in the branch
decomposition we may impose \(\varepsilon_1=0\). This leaves
\(2^{n-1}\) possible reflection patterns and gives
\eqref{eq:O-branch-gauge}.
\end{proof}

\begin{remark}
Theorem~\ref{thm:SO-dynamic-static} should be distinguished from imposing
orthogonal invariance directly on \(C\). In general,
\[
    C(Q_1x_1,\ldots,Q_nx_n)
\]
is allowed to depend on the relative orientations
\(Q_1,\ldots,Q_n\). This dependence is precisely what makes the
alignment problem nontrivial. Orthogonal action enters instead through
the dynamical representation of the residual velocity in the moving
frame.
\end{remark}

\section{Barycentric costs and invariant Wasserstein barycenters}
\label{sec:barycentric}

We now specialize the static invariant problem to the quadratic barycentric
cost. This class is particularly natural in the multi-marginal setting,
since the corresponding classical MMOT problem is equivalent to the
Wasserstein barycenter problem; see, for instance,
\cite{agueh2011barycenters}.

Let \(\lambda_1,\ldots,\lambda_n>0\) satisfy
\(\sum_{i=1}^n\lambda_i=1\), and define $C_\lambda(x_1,\ldots,x_n)  := \min_{z\in\mathbb R^d} \sum_{i=1}^n \lambda_i |x_i-z|^2 $. The minimizing point is \(z=\sum_{i=1}^n\lambda_i x_i\), and therefore $C_\lambda(x_1,\ldots,x_n) = \sum_{i=1}^n\lambda_i|x_i|^2  - \left| \sum_{i=1}^n\lambda_i x_i \right|^2$.
In particular, \(C_\lambda\) is invariant under a common orthogonal
transformation of all its arguments, so the diagonal gauge structure of
Section~\ref{sec:static-gauge} applies.
\begin{proposition}[Invariant barycenter representation]
\label{prop:invariant-barycenter}
Let \(\mu_1,\ldots,\mu_n\in\mathcal P_2(\mathbb R^d)\), and let
\(C_\lambda\) be the barycentric cost defined above. Then
\begin{equation}
\label{eq:invariant-barycenter}
    \mathcal T_{C_\lambda}(\mu_1,\ldots,\mu_n)
    =
    \inf_{\nu\in\mathcal P_2(\mathbb R^d)}
    \sum_{i=1}^n
    \lambda_i
    \inf_{Q_i\in O(d)}
    W_2^2\bigl(\nu,(Q_i)_\#\mu_i\bigr).
\end{equation}
Equivalently, if we denote the Procrustes Wasserstein pseudo-metric by $d_{\mathrm{PW}}^2(\nu,\mu):= \inf_{Q\in O(d)} W_2^2\bigl(\nu,Q_\#\mu\bigr)$, then $\mathcal T_{C_\lambda}(\mu_1,\ldots,\mu_n) = \inf_{\nu\in\mathcal P_2(\mathbb R^d)} \sum_{i=1}^n  \lambda_i d_{\mathrm{PW}}^2(\nu,\mu_i)$.
\end{proposition}

\begin{remark}
For discrete measures, joint orthogonal alignment and its barycenter representation appear in \cite[Section~3]{lian2020unsupervised}, while Procrustes--Wasserstein barycenters are studied in \cite{adamo2025depth}. The identity above establishes the corresponding relation for arbitrary marginals in \(\mathcal P_2(\mathbb R^d)\). 
\end{remark}

\begin{proof}
Fix \(Q=(Q_1,\ldots,Q_n)\in O(d)^n\). By
Proposition~\ref{prop:transformed-marginals},
\begin{align*}
\inf_{\gamma\in\Pi(\mu_1,\ldots,\mu_n)}
\int
C_\lambda(Q_1x_1,\ldots,Q_nx_n)\,d\gamma(x) =
\inf_{\eta\in
\Pi((Q_1)_\#\mu_1,\ldots,(Q_n)_\#\mu_n)}
\int C_\lambda(y_1,\ldots,y_n)\,d\eta(y).
\end{align*}
For fixed \(Q\), the classical multi-marginal/barycenter equivalence
therefore gives
\[ \inf_{\eta\in  \Pi((Q_1)_\#\mu_1,\ldots,(Q_n)_\#\mu_n)}  \int C_\lambda\,d\eta  =    \inf_{\nu\in\mathcal P_2(\mathbb R^d)}  \sum_{i=1}^n  \lambda_i  W_2^2\bigl(\nu,(Q_i)_\#\mu_i\bigr);
\]
see \cite{agueh2011barycenters}. Taking the infimum over \(Q_1,\ldots,Q_n\in O(d)\), we obtain
\[  \mathcal T_{C_\lambda}(\mu_1,\ldots,\mu_n)  = \inf_{Q_1,\ldots,Q_n\in O(d)}  \inf_{\nu\in\mathcal P_2(\mathbb R^d)}  \sum_{i=1}^n  \lambda_i  W_2^2\bigl(\nu,(Q_i)_\#\mu_i\bigr).
\]
Since both operations are infima over the product space
\(O(d)^n\times\mathcal P_2(\mathbb R^d)\), their order may be exchanged.
Hence
\[  \mathcal T_{C_\lambda}(\mu_1,\ldots,\mu_n)  =  \inf_{\nu\in\mathcal P_2(\mathbb R^d)}  \inf_{Q_1,\ldots,Q_n\in O(d)}  \sum_{i=1}^n \lambda_i  W_2^2\bigl(\nu,(Q_i)_\#\mu_i\bigr).\]
For fixed \(\nu\), each \(Q_i\) occurs only in the \(i\)-th summand, and
therefore
\[   \inf_{Q_1,\ldots,Q_n\in O(d)}
    \sum_{i=1}^n
    \lambda_i  W_2^2\bigl(\nu,(Q_i)_\#\mu_i\bigr) =
    \sum_{i=1}^n
    \lambda_i
    \inf_{Q_i\in O(d)}
    W_2^2\bigl(\nu,(Q_i)_\#\mu_i\bigr).
\]
Substituting this identity gives
\eqref{eq:invariant-barycenter}. The formulation in terms of
\(d_{\mathrm{PW}}\) follows immediately from its definition.
\end{proof}
\subsection{Euclidean invariance and centering}
\label{subsec:euclidean-barycenter}
We now allow independent translations in addition to orthogonal
transformations. Let
\(E(d)=O(d)\ltimes\mathbb R^d\) denote the Euclidean group, acting by
\((Q,b)x=Qx+b\). For \(\mu\in\mathcal P_2(\mathbb R^d)\), we write
\[
    m(\mu):=\int_{\mathbb R^d}x\,d\mu(x),
    \qquad
    \bar\mu:=(\tau_{-m(\mu)})_\#\mu
\]
for its mean and centered version. The corresponding Euclidean-invariant barycentric value is
\[
    \mathcal T^{E}_{C_\lambda}(\mu_1,\ldots,\mu_n)
    :=
    \inf_{\substack{(Q_i,b_i)\in E(d)\\ i=1,\ldots,n}}
    \inf_{\gamma\in\Pi(\mu_1,\ldots,\mu_n)}
    \int
    C_\lambda(Q_1x_1+b_1,\ldots,Q_nx_n+b_n)\,d\gamma(x).
\]

The translation variables can be eliminated explicitly. Indeed, the
two-marginal centering reduction established in
\cite[Lemma~7]{toukam2026dynamical} gives, for
\(\nu,\mu\in\mathcal P_2(\mathbb R^d)\) and \(Q\in O(d)\),
\[
    \inf_{b\in\mathbb R^d}
    W_2^2\bigl(\nu,(Q,b)_\#\mu\bigr)
    =
    W_2^2\bigl(\bar\nu,Q_\#\bar\mu\bigr),
\]
with minimizing translation
\(b^\ast=m(\nu)-Qm(\mu)\).

\begin{proposition}[Centering reduction under Euclidean invariance]
\label{prop:euclidean-centering}
Let
\(\mu_1,\ldots,\mu_n\in\mathcal P_2(\mathbb R^d)\).
Then
\begin{equation}
\label{eq:euclidean-centering}
    \mathcal T^{E}_{C_\lambda}(\mu_1,\ldots,\mu_n)
    =
    \inf_{\substack{\nu\in\mathcal P_2(\mathbb R^d)\\ m(\nu)=0}}
    \sum_{i=1}^n
    \lambda_i
    \inf_{Q_i\in O(d)}
    W_2^2\bigl(\nu,(Q_i)_\#\bar\mu_i\bigr).
\end{equation}
Equivalently,
\[
    \mathcal T^{E}_{C_\lambda}(\mu_1,\ldots,\mu_n)
    =
    \inf_{\substack{\nu\in\mathcal P_2(\mathbb R^d)\\ m(\nu)=0}}
    \sum_{i=1}^n
    \lambda_i d_{\mathrm{PW}}^2(\nu,\bar\mu_i).
\]
In particular, the Euclidean-invariant barycentric value depends only on
the centered marginals
\(\bar\mu_1,\ldots,\bar\mu_n\).
\end{proposition}

\begin{proof}
As in Proposition~\ref{prop:invariant-barycenter}, the classical
MMOT--Wasserstein barycenter equivalence
\cite{agueh2011barycenters} gives $\mathcal T^{E}_{C_\lambda}(\mu_1,\ldots,\mu_n) =  \inf_{\nu\in\mathcal P_2(\mathbb R^d)} \sum_{i=1}^n  \lambda_i \inf_{\substack{Q_i\in O(d)\\ b_i\in\mathbb R^d}}  W_2^2\bigl(\nu,(Q_i,b_i)_\#\mu_i\bigr)$.
Applying the centering reduction above to each term yields
\[
    \mathcal T^{E}_{C_\lambda}(\mu_1,\ldots,\mu_n)
    =
    \inf_{\nu\in\mathcal P_2(\mathbb R^d)}
    \sum_{i=1}^n
    \lambda_i
    \inf_{Q_i\in O(d)}
    W_2^2\bigl(\bar\nu,(Q_i)_\#\bar\mu_i\bigr).
\]
The right-hand side depends on \(\nu\) only through \(\bar\nu\). Since
\(\bar\nu\) ranges precisely over the centered measures in
\(\mathcal P_2(\mathbb R^d)\), this is exactly
\eqref{eq:euclidean-centering}. The equivalent formulation follows from
the definition of \(d_{\mathrm{PW}}\).
\end{proof}

\begin{remark}
The centering reduction also identifies the remaining translation freedom.
If \(\nu^\ast\) is an optimal centered barycenter, then every translate
\((\tau_a)_\#\nu^\ast\), \(a\in\mathbb R^d\), has the same
Euclidean-invariant value. For fixed optimal rotations \(Q_i^\ast\), the
corresponding translations are $b_i^\ast=a-Q_i^\ast m(\mu_i), \quad i=1,\ldots,n$. 
\end{remark}
\subsection{Explicit characterization for Gaussian marginals} We now derive an explicit solution of the Euclidean-invariant MMOT problem with quadratic barycentric cost for $n$ Gaussian marginals. The following result provides a multi-marginal counterpart of the explicit two-marginal Gaussian Procrustes--Wasserstein formulas obtained in \cite[Theorem~5.1]{adamo2026neural} and \cite[Theorem~4]{toukam2026dynamical}. 
\begin{theorem}[Explicit Gaussian solution of the Euclidean-invariant barycentric MMOT problem]
\label{thm:gaussian-invariant-mmOT}
Let $\mu_i=\mathcal N(m_i,\Sigma_i)\in\mathcal P_2(\mathbb R^d), \quad i=1,\ldots,n$, where \(\Sigma_i\in\mathbb S_+^d\). Choose an eigendecomposition $\Sigma_i=P_iA_iP_i^\top,\quad A_i=\operatorname{diag}(a_{i,1},\ldots,a_{i,d})$, with $0\le a_{i,1}\le\cdots\le a_{i,d}$, and set $r_i:= \bigl(\sqrt{a_{i,1}},\ldots,\sqrt{a_{i,d}}\bigr),  \quad r_\lambda:=\sum_{i=1}^n\lambda_i r_i$,
as well as $A_\lambda^{1/2}:= \sum_{i=1}^n\lambda_i A_i^{1/2},\quad A_\lambda:=(A_\lambda^{1/2})^2.$ Then the Euclidean-invariant barycentric MMOT value is
\begin{equation}
\label{eq:gaussian-euclidean-value}
    \mathcal T^{E}_{C_\lambda}(\mu_1,\ldots,\mu_n)
    =
    \sum_{i=1}^n\lambda_i\|r_i-r_\lambda\|^2
    =
    \frac12
    \sum_{i,j=1}^n
    \lambda_i\lambda_j
    \|r_i-r_j\|^2 .
\end{equation}
Equivalently, in terms of the centered Procrustes--Wasserstein distance,
\[ \mathcal T^{E}_{C_\lambda}(\mu_1,\ldots,\mu_n) =
    \frac12
    \sum_{i,j=1}^n
    \lambda_i\lambda_j
    d_{\mathrm{PW}}^2(\bar\mu_i,\bar\mu_j).
\]
More precisely, let \(Z\sim\mathcal N(0,I_d)\) and define $X_i:=m_i+P_iA_i^{1/2}Z, \quad i=1,\ldots,n$.
Thus the pair consisting of \(\gamma^\ast:=\operatorname{Law}(X_1,\ldots,X_n)\) and the rigid motions \eqref{eq:optimal-gaussian-alignments} is optimal. The coupling $\gamma^\ast $ is the possibly degenerate Gaussian measure $\gamma^\ast = \mathcal N(M,\Gamma) \quad\text{on }(\mathbb R^d)^n$, where $M=(m_1,\ldots,m_n)$ and the \(d\times d\) blocks of \(\Gamma\) are
\begin{equation}
\label{eq:optimal-gaussian-block-covariance}  \Gamma_{ij}  =
    P_iA_i^{1/2}A_j^{1/2}P_j^\top,
    \qquad 1\le i,j\le n.
\end{equation}
For any \(P\in O(d)\) and \(m\in\mathbb R^d\), the pair consisting of $\gamma^\ast$ and the rigid motions
\begin{equation}
\label{eq:optimal-gaussian-alignments}
    Q_i^\ast=PP_i^\top,
    \qquad
    b_i^\ast=m-Q_i^\ast m_i
\end{equation}
is optimal. Under these transformations, $Q_i^\ast X_i+b_i^\ast = m+PA_i^{1/2}Z$, and their weighted barycentric projection is $\sum_{i=1}^n \lambda_i(Q_i^\ast X_i+b_i^\ast)  =  m+PA_\lambda^{1/2}Z$.
Consequently, its law is
\begin{equation}
\label{eq:gaussian-invariant-barycenter}
    \nu_{m,P}^\ast =
    \mathcal N\bigl(m,PA_\lambda P^\top\bigr).
\end{equation}
Thus the covariance eigenvalues of this invariant Gaussian barycenter are
\[
    \left(
        \sum_{i=1}^n\lambda_i\sqrt{a_{i,1}}
    \right)^2,
    \ldots,
    \left(
        \sum_{i=1}^n\lambda_i\sqrt{a_{i,d}}
    \right)^2.
\]
\end{theorem}
\begin{proof}
We first derive a lower bound valid for arbitrary admissible rigid motions
and couplings. Recall that the quadratic barycentric cost admits the
pairwise representation
\[
    C_\lambda(y_1,\ldots,y_n)
    =
    \frac12\sum_{i,j=1}^n
    \lambda_i\lambda_j |y_i-y_j|^2.
\]
Let \((Q_i,b_i)\in E(d)\), \(i=1,\ldots,n\), and let
\(\gamma\in\Pi(\mu_1,\ldots,\mu_n)\). If \(\gamma_{ij}\) denotes the
\((i,j)\)-marginal of \(\gamma\), then
\begin{align*}
\int C_\lambda(Q_1x_1+b_1,\ldots,Q_nx_n+b_n)\,d\gamma(x)=
\frac12\sum_{i,j=1}^n\lambda_i\lambda_j
\int
\bigl|
Q_i x_i+b_i-Q_jx_j-b_j
\bigr|^2\,d\gamma_{ij}(x_i,x_j).
\end{align*}
For each pair \(i,j\), the measure obtained from \(\gamma_{ij}\) by the
map $(x_i,x_j) \longmapsto (Q_i x_i+b_i,Q_jx_j+b_j)$ is a coupling of
\((Q_i,b_i)_\#\mu_i\) and \((Q_j,b_j)_\#\mu_j\). Hence $\int  \bigl|  Q_i x_i+b_i-Q_jx_j-b_j  \bigr|^2\,d\gamma_{ij} \geq W_2^2\bigl(
 (Q_i,b_i)_\#\mu_i,  (Q_j,b_j)_\#\mu_j
    \bigr)$.
Since the quadratic Wasserstein distance is invariant under a common
Euclidean isometry, the right-hand side is bounded from below by the
Euclidean Procrustes--Wasserstein distance between \(\mu_i\) and
\(\mu_j\). Indeed, $W_2^2\!\left(
(Q_i,b_i)_\#\mu_i, (Q_j,b_j)_\#\mu_j
\right) = W_2^2\!\left(
\mu_i, (R_{ij},c_{ij})_\#\mu_j
\right)$, where $R_{ij}=Q_i^\top Q_j$ and $c_{ij}=Q_i^\top(b_j-b_i)$.
Hence $W_2^2\!\left(
(Q_i,b_i)_\#\mu_i, (Q_j,b_j)_\#\mu_j
\right) \ge \inf_{(Q,b)\in E(d)}
W_2^2\!\left(\mu_i,(Q,b)_\#\mu_j\right)$. By the centering reduction
\cite[Lemma~7]{toukam2026dynamical} and the explicit Gaussian formula
\cite[Theorem~4]{toukam2026dynamical},
\[
    \inf_{(Q,b)\in E(d)}
    W_2^2\bigl(\mu_i,(Q,b)_\#\mu_j\bigr)
    =
    d_{\mathrm{PW}}^2(\bar\mu_i,\bar\mu_j)
    =
    \|r_i-r_j\|^2.
\]
It follows that every admissible competitor satisfies
\begin{equation}
\label{eq:gaussian-mmOT-lower-bound}
    \int
    C_\lambda(Q_1x_1+b_1,\ldots,Q_nx_n+b_n)\,d\gamma(x)
    \geq
    \frac12\sum_{i,j=1}^n
    \lambda_i\lambda_j\|r_i-r_j\|^2.
\end{equation}
We next construct a competitor attaining this bound. Let
\(Z\sim\mathcal N(0,I_d)\) and set $X_i:=m_i+P_iA_i^{1/2}Z, \quad i=1,\ldots,n$. Since $\mathbb E[X_i]=m_i,  \quad \operatorname{Cov}(X_i) = P_iA_iP_i^\top=\Sigma_i$, we have \(X_i\sim\mu_i\). Thus
\(\gamma^\ast:=\operatorname{Law}(X_1,\ldots,X_n)\) belongs to
\(\Pi(\mu_1,\ldots,\mu_n)\). It is Gaussian on
\((\mathbb R^d)^n\), with mean
\(M=(m_1,\ldots,m_n)\), and its cross-covariance blocks are
\[ \operatorname{Cov}(X_i,X_j)  =  P_iA_i^{1/2}A_j^{1/2}P_j^\top,\]
which gives \eqref{eq:optimal-gaussian-block-covariance}. Fix now \(P\in O(d)\) and \(m\in\mathbb R^d\), and choose $Q_i^\ast=PP_i^\top, \quad  b_i^\ast=m-Q_i^\ast m_i$.
Then
\[Q_i^\ast X_i+b_i^\ast = m+PA_i^{1/2}Z.\]
In particular, for every \(i,j\),
\[ \mathbb E \bigl| Q_i^\ast X_i+b_i^\ast - Q_j^\ast X_j-b_j^\ast \bigr|^2  =  \operatorname{tr}    \bigl(A_i^{1/2}-A_j^{1/2}\bigr)^2  =  \|r_i-r_j\|^2.\]
Thus the coupling \(\gamma^\ast\), together with the rigid motions
\((Q_i^\ast,b_i^\ast)\), attains equality in
\eqref{eq:gaussian-mmOT-lower-bound}. Consequently,
\[
    \mathcal T^E_{C_\lambda}(\mu_1,\ldots,\mu_n)
    =
    \frac12\sum_{i,j=1}^n
    \lambda_i\lambda_j\|r_i-r_j\|^2.
\]
The weighted variance identity $\frac12\sum_{i,j=1}^n \lambda_i\lambda_j\|r_i-r_j\|^2  =  \sum_{i=1}^n  \lambda_i\|r_i-r_\lambda\|^2, \quad    r_\lambda=\sum_{i=1}^n\lambda_i r_i$,
gives \eqref{eq:gaussian-euclidean-value}. The equivalent formulation in
terms of \(d_{\mathrm{PW}}\) follows again from
\cite[Theorem~4]{toukam2026dynamical}. It remains to identify the associated barycenter. Under the optimal rigid
motions, the barycentric projection of the coupling is
\[ \sum_{i=1}^n \lambda_i(Q_i^\ast X_i+b_i^\ast) =  m+ P\left(  \sum_{i=1}^n\lambda_i A_i^{1/2}\right)Z = m+PA_\lambda^{1/2}Z. \]
Its law is therefore $\nu_{m,P}^\ast = \mathcal N\bigl(m,PA_\lambda P^\top\bigr)$.
By the classical correspondence between quadratic barycentric MMOT and
Wasserstein barycenters
\cite[Section 4]{agueh2011barycenters}, equivalently by
Proposition~\ref{prop:invariant-barycenter} together with
Proposition~\ref{prop:euclidean-centering}, this measure is a
Euclidean-invariant barycenter. Since
\[
    A_\lambda^{1/2}
    =
    \operatorname{diag}
    \left(
        \sum_{i=1}^n\lambda_i\sqrt{a_{i,1}},
        \ldots,
        \sum_{i=1}^n\lambda_i\sqrt{a_{i,d}}
    \right),
\]
its covariance eigenvalues are precisely
\[
    \left(
        \sum_{i=1}^n\lambda_i\sqrt{a_{i,1}}
    \right)^2,
    \ldots,
    \left(
        \sum_{i=1}^n\lambda_i\sqrt{a_{i,d}}
    \right)^2.
\]
This proves all the assertions.
\end{proof}

\section{Riemannian and Lie-group extensions}\label{sec:riemannian}
The preceding sections were formulated in Euclidean space and for orthogonal or Euclidean transformations. We now show that the dynamical mechanism behind the moving-frame construction admits an intrinsic formulation on Riemannian manifolds. The key point is that Euclidean displacement \(x-z\) must be replaced by a fixed-endpoint Lagrangian action, while global symmetries are represented by isometric Lie-group actions on the base manifold.
\subsection{Intrinsic Pass-Shenfeld dynamical MMOT on Riemannian manifolds}
\label{sec:riemannian-pass-shenfeld}

Let $(M,g)$ be a smooth, connected, complete, finite-dimensional
Riemannian manifold without boundary, and set $ X:=M^n,  \mathcal{G}:=g^{\oplus n}$.
Let $p\in\mathcal P(X)$ and $\mu_1,\ldots,\mu_n\in\mathcal P(M)$. Fix $q>1$ and let
$L:TX\longrightarrow[0,+\infty]$ be a lower semicontinuous
Lagrangian, convex on each tangent fibre, and satisfying
\begin{equation}
\label{eq:C-coercivity}
    L(x,v)\geq a|v|_\mathcal{G}^q-b
\end{equation}
for some $a>0$ and $b\geq0$. For $z,x\in X$, define
the fixed-endpoint action
\begin{equation}
\label{eq:riemannian-endpoint-action}
    \mathcal A_L(z,x)
    :=
    \inf_{\substack{\Gamma\in AC^q([0,1];X)\\
                     \Gamma_0=z,\ \Gamma_1=x}}
    \int_0^1 L(\Gamma_t,\dot\Gamma_t)\,dt.
\end{equation}
We assume that $\mathcal A_L$ is Borel measurable and
that there exists a Borel set $Z_p\subset X$, with
$p(Z_p)=1$, such that
\begin{equation}
\label{eq:p-action-invariance}
    \mathcal A_L(z,x)=\mathcal A_L(z',x)
    \qquad
    \text{for every }x\in X
    \text{ and every }z,z'\in Z_p.
\end{equation}
We denote the common value by
$C_p(x):=\mathcal A_L(z,x),\, z\in Z_p$. In particular, $C_p:X\to[0,+\infty]$ is Borel measurable. The reference law $p$ is fixed throughout this section, including in the
invariant problem of Section~\ref{subsec:lie-group-invariant}, and prescribes the initial condition
$\pi_0=p$. Condition \eqref{eq:p-action-invariance} ensures that every
starting point in the full $p$-measure set $Z_p$ induces the same terminal
cost $C_p$.

The associated static multi-marginal value is 
\begin{equation}
\label{eq:riemannian-static-PS}
    \mathsf S_{{C_p}}(\mu_1,\ldots,\mu_n)
    :=
    \inf_{\gamma\in\Pi(\mu_1,\ldots,\mu_n)}
    \int_X C_p(x)\,d\gamma(x).
\end{equation}

We next introduce the dynamical problem. Let
$\mathcal C_M(p;\mu_1,\ldots,\mu_n)$ be the class of pairs $(\pi,V)$
such that $\pi:[0,1]\to\mathcal P(X)$ is narrowly continuous,
$V:(0,1)\times X\to TX$ is a Borel vector field with
$V_t(x)\in T_xX$ for $(dt\otimes\pi_t)$-a.e.\ $(t,x)$, and
\begin{equation}
\label{eq:q-integrability-PS}
    \int_0^1\int_X |V_t(x)|_\mathcal{G}^q\,d\pi_t(x)\,dt<\infty.
\end{equation}
The continuity equation
\begin{equation}
\label{eq:riemannian-PS-CE}
    \partial_t\pi_t+\operatorname{div}_\mathcal{G}(\pi_tV_t)=0
\end{equation}
is required in the distributional sense, namely $\int_0^1\int_X \Big(   \partial_t\varphi(t,x) +  \langle\nabla_\mathcal{G}\varphi(t,x),V_t(x)\rangle_\mathcal{G} \Big) \,d\pi_t(x)\,dt   =0$
for every $\varphi\in C_c^\infty((0,1)\times X)$. We impose
\begin{equation}
\label{eq:PS-boundary-data}
    \pi_0=p,
    \qquad
    (P_i)_\#\pi_1=\mu_i,
    \quad i=1,\ldots,n.
\end{equation}
The dynamical value is
\begin{equation}
\label{eq:riemannian-dynamic-PS}
    \mathsf D_{L,p}(\mu_1,\ldots,\mu_n)
    :=
    \inf_{(\pi,V)\in\mathcal C_M(p;\mu_1,\ldots,\mu_n)}
    \int_0^1\int_X
    L(x,V_t(x))\,d\pi_t(x)\,dt.
\end{equation}

For the reverse construction below, we assume in addition that the
fixed-endpoint action admits a measurable minimizing selection: there
exists a Borel map
\[
    S:Z_p\times X\longrightarrow C([0,1];X),
    \qquad
    (z,x)\longmapsto S(z,x)=:\Gamma^{z,x},
\]
whose values belong to $AC^q([0,1];X)$ and satisfy
\begin{equation}
\label{eq:measurable-action-selection}
    \Gamma^{z,x}_0=z,
    \qquad
    \Gamma^{z,x}_1=x,
    \qquad
    \int_0^1
    L(\Gamma^{z,x}_t,\dot\Gamma^{z,x}_t)\,dt
    =
    \mathcal A_L(z,x)
\end{equation}
for every $(z,x)\in Z_p\times X$.\\
\medskip
\noindent\textbf{Example (Point initial data on a Hadamard manifold).}
Let $M$ be a complete, simply connected Riemannian manifold of nonpositive
sectional curvature, for example hyperbolic space. Fix
$o=(o_1,\ldots,o_n)\in X$ and take
\[
    p=\delta_o,
    \qquad
    L(x,v)=\frac14|v|_{\mathcal G}^{4}.
\]
For every $\Gamma\in AC^4([0,1];X)$ joining $z$ to $x$,
H\"older's inequality gives
\[
\int_0^1 |\dot\Gamma_t|_\mathcal{G}^4\,dt
\ge
\left(\int_0^1 |\dot\Gamma_t|_\mathcal{G}\,dt\right)^4
=
\operatorname{Length}(\Gamma)^4
\ge
d_\mathcal{G}(z,x)^4.
\]
Hence $\mathcal A_L(z,x)\ge \frac14 d_\mathcal{G}(z,x)^4$. On the other hand, let $\Gamma^\ast$ be the constant-speed minimizing geodesic from $z$ to $x$.  By definition of $\mathcal A_L$, we have $\mathcal A_L(z,x)\le \frac14\int_0^1 |\dot\Gamma_t^\ast|_\mathcal{G}^4\,dt $. Since $\operatorname{Length}(\Gamma^\ast) = \int_0^1 |\dot\Gamma_t^\ast|_\mathcal{G}\,dt = d_\mathcal{G}(z,x)$, and $|\dot\Gamma_t^\ast|_\mathcal{G}$ is constant on $[0,1]$, we have $|\dot\Gamma_t^\ast|_\mathcal{G}=d_\mathcal{G}(z,x)$. Therefore
\[ \mathcal A_L(z,x)\le \frac14\int_0^1 |\dot\Gamma_t^\ast|_\mathcal{G}^4\,dt = \frac14 d_\mathcal{G}(z,x)^4, \]
so the lower bound is attained and
\[ \mathcal A_L(z,x) = \frac14 d_\mathcal{G}(z,x)^4, \quad C_p(x) = \frac14 \left( \sum_{i=1}^n d_g(o_i,x_i)^2 \right)^2. \]
Condition \eqref{eq:p-action-invariance} holds with $Z_p=\{o\}$,
and coercivity holds with $q=4$, $a=1/4$, and $b=0$.
The product manifold $(X,\mathcal G)$ is also Hadamard. By
\cite[Theorem~12.8 and Proposition~12.9, p.~352]{lee2018riemannian},
$\exp_o:T_oX\to X$ is a diffeomorphism, and the unique constant-speed
minimizing geodesic from $o$ to $x$ is
\[
    \Gamma_t^{o,x}
    =\exp_o\bigl(t\exp_o^{-1}(x)\bigr),
    \qquad t\in[0,1].
\]
The map $x\mapsto\Gamma^{o,x}$ is continuous into $C([0,1];X)$
with the uniform topology and therefore provides the Borel minimizing
selection required in \eqref{eq:measurable-action-selection}.
\begin{theorem}[Riemannian Pass--Shenfeld-type formulation]
\label{thm:riemannian-pass-shenfeld}
Under the preceding assumptions,
\[
    \mathsf D_{L,p}(\mu_1,\ldots,\mu_n)
    =
    \mathsf S_{{C_p}}(\mu_1,\ldots,\mu_n).
\]
Moreover, if the common value is finite, then every dynamical minimizer $(\pi^\ast,V^\ast)$ of \eqref{eq:riemannian-dynamic-PS} has a terminal measure $\pi^\ast_1$ that is an optimal coupling for \eqref{eq:riemannian-static-PS}, and conversely every static optimizer is the terminal measure of a dynamical minimizer.
\end{theorem}

\begin{proof}
We first prove $\mathsf D_{L,p}\geq\mathsf S_{{C_p}}$. Let $(\pi,V)\in\mathcal C_M(p;\mu_1,\ldots,\mu_n)$. \\Since $q>1$, \eqref{eq:q-integrability-PS} implies $\int_0^1\int_X |V_t(x)|_\mathcal{G}\,d\pi_t(x)\,dt<\infty$. The superposition principle of Ambrosio–Gigli–Savaré (see \cite{ambrosio2005gradient} and \cite[Theorem 5.8]{bernard2008young} for the version used here) for the continuity equation therefore yields a probability measure $\eta$. Moreover, $\int\!\!\int_0^1 |\dot\Gamma_t|_{\mathcal G}^q\,dt\,d\eta(\Gamma) = \int_0^1\int_X |V_t|_{\mathcal G}^q\,d\pi_t\,dt<\infty$, so \(\eta\) is concentrated on \(AC^q([0,1];X)\) and we have
\begin{equation}
\label{eq:superposition-PS}
    (e_t)_\#\eta=\pi_t
    \quad\text{for every }t\in[0,1],
    \qquad
    \dot\Gamma_t=V_t(\Gamma_t)
\end{equation}
for $(dt\otimes\eta)$-a.e.\ $(t,\Gamma)$. Using \eqref{eq:superposition-PS}, Tonelli's theorem \cite[Theorem 2.37(a)]{folland1999real}, and the definition of $\mathcal A_L$, we obtain
\[
\begin{aligned}
    \int_0^1\int_X
    L(x,V_t(x))\,d\pi_t(x)\,dt=
    \int_{AC^q([0,1];X)}
    \int_0^1
    L(\Gamma_t,\dot\Gamma_t)\,dt\,d\eta(\Gamma) \geq
    \int_{AC^q([0,1];X)}
    \mathcal A_L(\Gamma_0,\Gamma_1)\,d\eta(\Gamma).
\end{aligned}
\]
Since $(e_0)_\#\eta=p$ and $p(Z_p)=1$, one has
$\Gamma_0\in Z_p$ for $\eta$-a.e.\ $\Gamma$. Hence, by
\eqref{eq:p-action-invariance}, $\mathcal A_L(\Gamma_0,\Gamma_1)=C_p(\Gamma_1) \quad\text{for }\eta\text{-a.e. }\Gamma$. Consequently,
\[
\begin{aligned}
\int_0^1\int_X L(x,V_t(x))\,d\pi_t(x)\,dt \geq \int C_p(\Gamma_1)\,d\eta(\Gamma)= \int_X C_p(x)\,d\pi_1(x) \geq \mathsf S_{{C_p}},
\end{aligned}
\]
where the last inequality follows from
$\pi_1\in\Pi(\mu_1,\ldots,\mu_n)$. Taking the infimum over all
admissible $(\pi,V)$ gives
\begin{equation}
\label{eq:D-ge-S}
    \mathsf D_{L,p}\geq\mathsf S_{{C_p}}.
\end{equation}
We now prove the reverse inequality. Let
$\gamma\in\Pi(\mu_1,\ldots,\mu_n)$ satisfy $\int_X C_p\,d\gamma<\infty$, and choose any $Q\in\Pi(p,\gamma)$. Since the first marginal of $Q$ is $p$, one has $Q(Z_p\times X)=1$. Using the measurable selection
\eqref{eq:measurable-action-selection}, define
$\eta:=S_\#Q$ and $\pi_t:=(e_t)_\#\eta$.
Continuity of the paths and dominated convergence show that
$t\mapsto\pi_t$ is narrowly continuous. The endpoint conditions give
$\pi_0=p$ and $\pi_1=\gamma$, so \eqref{eq:PS-boundary-data} holds. By the coercivity assumption \eqref{eq:C-coercivity}, $a\int_0^1|\dot\Gamma_t|_{\mathcal G}^q\,dt  \leq \int_0^1 L(\Gamma_t, \dot\Gamma_t)\,dt+b$.
Using \eqref{eq:measurable-action-selection},
\eqref{eq:p-action-invariance}, and the definition of $\eta$, we obtain
\[
\begin{aligned}
    \int\int_0^1|\dot\Gamma_t|_{\mathcal G}^q\,dt\,d\eta(\Gamma)
    &\leq \frac{1}{a}
    \left(\int_{X\times X}\mathcal A_L(z,x)\,dQ(z,x)+b\right) \\
    &= \frac{1}{a}
    \left(\int_X C_p(x)\,d\gamma(x)+b\right)
    <\infty.
\end{aligned}
\]
Consider the measure $dt\otimes\eta$ on
$(0,1)\times AC^q([0,1];X)$ and disintegrate it with respect to the map
\[
    (t,\Gamma)\longmapsto(t,\Gamma_t).
\]
This gives a family of conditional probability measures
$\{\eta_{t,x}\}_{(t,x)}$ such that, for every integrable function $F$,
\[
\begin{aligned}
    \int_0^1\int F(t,\Gamma)\,d\eta(\Gamma)\,dt
    &=
    \int_0^1\int_X
    \left(\int F(t,\Gamma)\,d\eta_{t,x}(\Gamma)\right)
    d\pi_t(x)\,dt.
\end{aligned}
\]
For \((dt\otimes\pi_t)\)-a.e.\ \((t,x)\), the paths satisfy
\(\Gamma_t=x\) for \(\eta_{t,x}\)-a.e.\ \(\Gamma\). Interpreting the
corresponding velocities through the associated transport measure, the
preceding bound and the disintegration formula show that they are
integrable for \((dt\otimes\pi_t)\)-a.e.\ \((t,x)\). Following the
barycentric construction for transport measures in
\cite[Section~4]{bernard2008young}, we define
\begin{equation}
\label{eq:barycentric-velocity-PS}
    V_t(x):=\int \dot\Gamma_t\,d\eta_{t,x}(\Gamma)\in T_xX,
\end{equation}
where the integral is understood through the corresponding conditional
velocity measure. The resulting field has a Borel representative and
satisfies the corresponding continuity equation; see
\cite[Section~4, especially Lemmas~4.5--4.6]{bernard2008young}.
By convexity of $v\mapsto |v|_{\mathcal G}^q$, $|V_t(x)|_{\mathcal G}^q \leq \int |\dot\Gamma_t|_{\mathcal G}^q\,d\eta_{t,x}(\Gamma)$. 
Integrating and using the disintegration formula gives
\begin{equation}
\label{eq:q-bound-barycentric}
    \int_0^1\int_X |V_t(x)|_{\mathcal G}^q\,d\pi_t(x)\,dt
    \leq \int\int_0^1 |\dot\Gamma_t|_{\mathcal G}^q\,dt\,d\eta(\Gamma)
    <\infty.
\end{equation}
Thus \eqref{eq:q-integrability-PS} holds.

We next verify the continuity equation. Let
$\varphi\in C_c^\infty((0,1)\times X)$. For $\eta$-a.e.\ curve
$\Gamma$, the chain rule for absolutely continuous curves gives $\frac{d}{dt}\varphi(t,\Gamma_t)  =  \partial_t\varphi(t,\Gamma_t)  + \langle  \nabla_\mathcal{G}\varphi(t,\Gamma_t),   \dot\Gamma_t  \rangle_\mathcal{G}$ for a.e.\ $t$. Integrating in $t$ and then with respect to $\eta$ yields
\[
    \int_0^1\int
    \Big(
        \partial_t\varphi(t,\Gamma_t)
        +
        \langle
            \nabla_\mathcal{G}\varphi(t,\Gamma_t),
            \dot\Gamma_t
        \rangle_\mathcal{G}
    \Big)
    d\eta(\Gamma)\,dt
    =0.
\]
After disintegration and using \eqref{eq:barycentric-velocity-PS}, this
becomes $\int_0^1\int_X \Big(  \partial_t\varphi(t,x) + \langle\nabla_\mathcal{G}\varphi(t,x),V_t(x)\rangle_\mathcal{G}  \Big) d\pi_t(x)\,dt =0$. Hence $(\pi,V)$ satisfies \eqref{eq:riemannian-PS-CE} and is therefore an element of $\mathcal C_M(p;\mu_1,\ldots,\mu_n)$. Finally, the convexity of $L(x,\cdot)$ and \eqref{eq:barycentric-velocity-PS} imply $L(x,V_t(x))  \leq \int L(x,\dot\Gamma_t)\,d\eta_{t,x}(\Gamma)$ for $(dt\otimes\pi_t)$-a.e.\ $(t,x)$. Integrating and using the disintegration formula gives
\[
\begin{aligned}
\int_0^1\int_X  L(x,V_t(x))\,d\pi_t(x)\,dt\leq \int  \int_0^1  L(\Gamma_t,\dot\Gamma_t)\,dt\,d\eta(\Gamma)= \int_{X\times X} \mathcal A_L(z,x)\,dQ(z,x) = \int_X C_p(x)\,d\gamma(x).
\end{aligned}
\]
Since this holds for every
$\gamma\in\Pi(\mu_1,\ldots,\mu_n)$ with finite static cost, $\mathsf D_{L,p}\leq\mathsf S_{{C_p}}$.
Together with \eqref{eq:D-ge-S}, this proves $\mathsf D_{L,p}=\mathsf S_{{C_p}}$. Suppose now that $(\pi^\ast,V^\ast)$ is dynamically minimizing. The first part of the proof gives
\[ \mathsf S_{{C_p}}  \leq  \int_X C_p\,d\pi^\ast_1  \leq  \mathsf D_{L,p}  =  \mathsf S_{{C_p}}.\]
Thus $\int_X C_p\,d\pi^\ast_1=\mathsf S_{{C_p}}$, and $\pi^\ast_1$ is a static optimal coupling. Conversely, let $\gamma^\ast$ be a static optimal coupling. Applying
the preceding construction with $\gamma=\gamma^\ast$ produces an
admissible pair $(\pi,V)$ satisfying $\pi_1=\gamma^\ast$ and
\[\int_0^1\int_X  L(x,V_t(x))\,d\pi_t(x)\,dt  \leq  \int_XC_p\,d\gamma^\ast =  \mathsf S_{{C_p}} =    \mathsf D_{L,p}.
\]
Hence equality holds throughout and $(\pi,V)$ is dynamically minimizing.
\end{proof}
\begin{remark}
\label{rem:euclidean-pass-shenfeld}
In the Euclidean ambient case \(M=\mathbb R^d\), if the Lagrangian is
independent of the base point, \(L(x,v)=L(v)\), convexity and straight-line
interpolation yield
\[
\mathcal A_L(z,x)=L(x-z).
\]
In particular, the $p$-translation-invariance condition of Pass--Shenfeld implies \eqref{eq:p-action-invariance}, with induced static cost $C_p(x)=L(x)$. Thus the compatibility condition in  Theorem~\ref{thm:riemannian-pass-shenfeld} provides an intrinsic analogue of their Euclidean condition.
\end{remark}

\subsection{Lie-group invariant dynamics}
\label{subsec:lie-group-invariant}

We now incorporate symmetries of the base manifold into the preceding
dynamical formulation. Let $\mathsf H$ be a finite-dimensional Lie group
acting smoothly and isometrically on $(M,g)$. We write
$\Phi_a(x):=a\cdot x$, for $a\in\mathsf H$ and $x\in M$, and denote
the Lie algebra of $\mathsf H$ by $\mathfrak h$. The componentwise action
of $\mathsf H^n$ on $X=M^n$ will be denoted by the same symbol. Since the
action on $M$ is isometric, the induced action on $(X,\mathcal G)$ is
also isometric.

For $\xi\in\mathfrak h$, let
\[
    \xi_M(x)
    :=
    \left.\frac{d}{ds}\right|_{s=0}\exp(s\xi)\cdot x
\]
be the associated fundamental vector field. Accordingly, for
$\boldsymbol\xi=(\xi_1,\ldots,\xi_n)\in\mathfrak h^n$, we set
$\boldsymbol\xi_X(x_1,\ldots,x_n)
:=\bigl((\xi_1)_M(x_1),\ldots,(\xi_n)_M(x_n)\bigr)$.
Let $\mathsf H_0$ denote the identity component of $\mathsf H$. The
corresponding invariant static value is
\begin{equation}
\label{eq:H-static}
    \mathsf S^{\mathsf H}_{{C_p}}
    :=
    \inf_{a=(a_1,\ldots,a_n)\in\mathsf H_0^n}
    \mathsf S_{{C_p}}
    \bigl(
        (a_1)_\#\mu_1,\ldots,(a_n)_\#\mu_n
    \bigr).
\end{equation}
For the dynamical formulation, let
$\mathcal C_M^{\mathsf H}(p;\mu_1,\ldots,\mu_n)$ consist of triples
$(\pi,V,\boldsymbol\xi)$ such that
$\pi:[0,1]\to\mathcal P(X)$ is narrowly continuous,
$V:(0,1)\times X\to TX$ is a Borel vector field, and
$\boldsymbol\xi\in L^1(0,1;\mathfrak h^n)$, with
$V_t(x)\in T_xX$ for $(dt\otimes\pi_t)$-a.e.\ $(t,x)$ and
\[
    \int_0^1\int_X |V_t(x)|_{\mathcal G}^q\,d\pi_t(x)\,dt<\infty.
\]
Writing $\boldsymbol\xi_{t,X}$ for the fundamental vector field induced
by $\boldsymbol\xi_t$, we require
\begin{equation}
\label{eq:H-continuity}
    \partial_t\pi_t+
    \operatorname{div}_{\mathcal G}
    \bigl(\pi_t(V_t+\boldsymbol\xi_{t,X})\bigr)=0
\end{equation}
in the distributional sense, with
$\pi_0=p$ and $(P_i)_\#\pi_1=\mu_i$ for $i=1,\ldots,n$. More precisely,
for every $\varphi\in C_c^\infty((0,1)\times X)$,
\[
    \int_0^1\int_X
    \Bigl(
        \partial_t\varphi+
        \langle\nabla_{\mathcal G}\varphi,
        V_t+\boldsymbol\xi_{t,X}\rangle_{\mathcal G}
    \Bigr)\,d\pi_t\,dt=0.
\]
For $\boldsymbol\xi\in L^1(0,1;\mathfrak h^n)$, let $a_t$ denote the
absolutely continuous solution of $\dot a_t=dR_{a_t}|_e\,\boldsymbol\xi_t$, $a_0=e$. Equivalently, for
matrix groups, $\dot a_ta_t^{-1}=\boldsymbol\xi_t$. With this convention,
$\frac{d}{dt}\Phi_{a_t}(x)= \boldsymbol\xi_{t,X}(\Phi_{a_t}(x))$ for a.e.\ $t$. We evaluate the action in the moving frame and define
\begin{equation}
\label{eq:H-dynamic}
    \mathsf D^{\mathsf H}_{L,p}
    :=
    \inf_{(\pi,V,\boldsymbol\xi)
    \in\mathcal C_M^{\mathsf H}(p;\mu_1,\ldots,\mu_n)}
    \int_0^1\int_X
    L\!\left(
        \Phi_{a_t}^{-1}(x),
        d\Phi_{a_t}^{-1}\big|_x V_t(x)
    \right)\,d\pi_t(x)\,dt.
\end{equation}
The path $a_t$ in the integrand is the path generated by $\boldsymbol\xi$. No invariance of $L$ under the induced action of $\mathsf H^n$ on $TX$ is assumed.

\begin{theorem}[Lie-group invariant formulation]
\label{thm:lie-group-invariant}
Under the assumptions of
Theorem~\ref{thm:riemannian-pass-shenfeld}, one has
\[
    \mathsf D^{\mathsf H}_{L,p}
    =
    \mathsf S^{\mathsf H}_{{C_p}}.
\]
\end{theorem}

\begin{proof}
Let $(\pi,V,\boldsymbol\xi)$ be admissible, and let
$a_t=(a_{1,t},\ldots,a_{n,t})$ be the path generated by
$\boldsymbol\xi$, with $a_0=e$. Define
$\widetilde\pi_t:=(\Phi_{a_t}^{-1})_\#\pi_t$ and
\[
    \widetilde V_t(y)
    :=
    d\Phi_{a_t}^{-1}\big|_{\Phi_{a_t}(y)}
    V_t(\Phi_{a_t}(y)).
\]
We claim that $(\widetilde\pi,\widetilde V)$ satisfies the ordinary
continuity equation \eqref{eq:riemannian-PS-CE}. Let
$\psi\in C_c^\infty((0,1)\times X)$ and set
$\varphi(t,x):=\psi(t,\Phi_{a_t}^{-1}(x))$. The path $a_t$ has compact
image, so $\varphi$ has compact support in space and time. It is
absolutely continuous in time and smooth in space. It can be used as a
test function in \eqref{eq:H-continuity} by approximation in time. Time mollification gives smooth test functions supported in a common compact set. Their spatial gradients converge uniformly, and their
time derivatives converge in $L^1$ in time with values in the
uniform norm on the spatial support. The spatial-gradient terms
therefore converge by the local integrability of $V+\xi_X$, and the
time-derivative term converges since each $\pi_t$ is a probability
measure.
Indeed, on its compact spatial support, the contribution of
$\boldsymbol\xi_{t,X}$ is bounded by an integrable multiple of
$|\boldsymbol\xi_t|$, while $V$ is integrable with respect to
$dt\otimes\pi_t$. For a.e.\ $t$, writing $y=\Phi_{a_t}^{-1}(x)$, we have
\[
    \partial_t\varphi(t,x)
    =
    \partial_t\psi(t,y)
    -
    \Bigl\langle
        \nabla_{\mathcal G}\psi(t,y),
        d\Phi_{a_t}^{-1}\big|_x\boldsymbol\xi_{t,X}(x)
    \Bigr\rangle_{\mathcal G}.
\]
Moreover, the chain rule gives
\[
    \bigl\langle
        \nabla_{\mathcal G}\varphi(t,x),
        V_t(x)+\boldsymbol\xi_{t,X}(x)
    \bigr\rangle_{\mathcal G}
    =
    \Bigl\langle
        \nabla_{\mathcal G}\psi(t,y),
        d\Phi_{a_t}^{-1}\big|_x
        \bigl(V_t(x)+\boldsymbol\xi_{t,X}(x)\bigr)
    \Bigr\rangle_{\mathcal G}.
\]
The two terms containing $\boldsymbol\xi_{t,X}$ cancel. Using
$\widetilde\pi_t=(\Phi_{a_t}^{-1})_\#\pi_t$, we obtain
\[
    \int_0^1\int_X
    \Bigl(
        \partial_t\psi+
        \langle\nabla_{\mathcal G}\psi,\widetilde V_t
        \rangle_{\mathcal G}
    \Bigr)\,d\widetilde\pi_t\,dt=0.
\]
Thus $(\widetilde\pi,\widetilde V)$ satisfies the ordinary continuity
equation. Moreover, $\widetilde\pi_0=p$, while
$(P_i)_\#\widetilde\pi_1=(\Phi_{a_{i,1}}^{-1})_\#\mu_i$.
The curve $t\mapsto\widetilde\pi_t$ is narrowly continuous. Since each
$\Phi_{a_t}$ is an isometry,
\[
    \int_0^1\int_X |\widetilde V_t|_{\mathcal G}^q
    \,d\widetilde\pi_t\,dt
    =
    \int_0^1\int_X |V_t|_{\mathcal G}^q\,d\pi_t\,dt
    <\infty.
\]
Hence $(\widetilde\pi,\widetilde V)$ is admissible for
\eqref{eq:riemannian-dynamic-PS}. By the definition of
$\widetilde V$ and a change of variables,
\[
    \int_0^1\int_X
    L\!\left(
        \Phi_{a_t}^{-1}(x),
        d\Phi_{a_t}^{-1}\big|_x V_t(x)
    \right)d\pi_t(x)\,dt
    =
    \int_0^1\int_X L(y,\widetilde V_t(y))
    \,d\widetilde\pi_t(y)\,dt.
\]
Theorem~\ref{thm:riemannian-pass-shenfeld} therefore yields
\[
    \int_0^1\int_X
    L\!\left(
        \Phi_{a_t}^{-1}(x),
        d\Phi_{a_t}^{-1}\big|_x V_t(x)
    \right)d\pi_t(x)\,dt
    \geq
    \mathsf S_{{C_p}}
    \bigl(
        (\Phi_{a_{1,1}}^{-1})_\#\mu_1,\ldots,
        (\Phi_{a_{n,1}}^{-1})_\#\mu_n
    \bigr).
\]
Taking the infimum over admissible triples and using the fact that
inversion preserves $\mathsf H_0$ gives
$\mathsf D^{\mathsf H}_{L,p}\geq\mathsf S^{\mathsf H}_{{C_p}}$. For the reverse inequality, suppose first that
$\mathsf S^{\mathsf H}_{{C_p}}<\infty$. Fix
$a=(a_1,\ldots,a_n)\in\mathsf H_0^n$ for which
\[
    \mathsf S_{{C_p}}
    \bigl(
        (\Phi_{a_1}^{-1})_\#\mu_1,\ldots,
        (\Phi_{a_n}^{-1})_\#\mu_n
    \bigr)<\infty.
\]
Choose a smooth curve $a_t$ in $\mathsf H^n$ joining $e$ to $a$.
For $\varepsilon>0$,
Theorem~\ref{thm:riemannian-pass-shenfeld} gives an admissible pair
$(\widetilde\pi,\widetilde V)$ with terminal marginals
$(\Phi_{a_i}^{-1})_\#\mu_i$, $i=1,\ldots,n$, and action at most
\[
    \mathsf S_{{C_p}}
    \bigl(
        (\Phi_{a_1}^{-1})_\#\mu_1,\ldots,
        (\Phi_{a_n}^{-1})_\#\mu_n
    \bigr)+\varepsilon.
\]
Set $\pi_t:=(\Phi_{a_t})_\#\widetilde\pi_t$ and define $V$ by
$V_t(\Phi_{a_t}(y)):=d\Phi_{a_t}|_y\,\widetilde V_t(y)$. Let
$\boldsymbol\xi_t$ be the infinitesimal generator of $a_t$. Reversing
the preceding change of variables shows that
$(\pi,V,\boldsymbol\xi)$ satisfies \eqref{eq:H-continuity}. Its initial
measure is $p$, its terminal marginals are $\mu_1,\ldots,\mu_n$, and
isometry preserves the required velocity integrability. Its moving-frame
action equals the action of $(\widetilde\pi,\widetilde V)$. Therefore
\[
    \mathsf D^{\mathsf H}_{{L,p}}
    \leq
    \mathsf S_{{C_p}}
    \bigl(
        (\Phi_{a_1}^{-1})_\#\mu_1,\ldots,
        (\Phi_{a_n}^{-1})_\#\mu_n
    \bigr)+\varepsilon.
\]
Taking the infimum over $a$ and letting $\varepsilon\downarrow0$ gives
$\mathsf D^{\mathsf H}_{L,p}\leq\mathsf S^{\mathsf H}_{{C_p}}$. If
$\mathsf S^{\mathsf H}_{{C_p}}=\infty$, the already established inequality gives equality in the extended-real sense. This completes
the proof.
\end{proof}

\begin{remark}[Euclidean rigid motions]
\label{rem:lie-group-euclidean}
For $M=\mathbb R^d$ and $\mathsf H=SO(d)$, one has
$\mathfrak h=\mathfrak{so}(d)$ and $\xi_M(x)=Ax$ for
$A\in\mathfrak{so}(d)$. Hence the invariant continuity equation becomes
\[
    \partial_t\pi_t+
    \operatorname{div}\!\left(
        \pi_t\bigl(
            V_t+(A_{1,t}x_1,\ldots,A_{n,t}x_n)
        \bigr)
    \right)=0.
\]
The action evaluates the residual velocity in the moving frame, as in
Section~\ref{sec:SOdynamictostaticmmot}. More generally, for
$\mathsf H=SE(d)=SO(d)\ltimes\mathbb R^d$, the fundamental fields are
$x\mapsto Ax+b$, and the same construction gives a rigid-motion
formulation.

For the full orthogonal group $O(d)$, the dynamical construction covers
the identity component $SO(d)$; the remaining components are obtained
through the corresponding reflection branches. The assumptions of
Theorem~\ref{thm:riemannian-pass-shenfeld}, including coercivity, remain
in force in this subsection.
\end{remark}

\section{Numerical illustration of the invariant dynamics}
\label{sec:numerics}

We illustrate the invariant dynamical formulation developed in
Section~\ref{sec:dynamic-orthogonal} through a numerical scheme for three
marginals in dimension two. Our aim is to examine how the rotational
variables interact with the multi-marginal transport dynamics, rather than
to conduct an extensive numerical study.

We take the reference measure to be
\[
p=\delta_0
\]
on the product space
\[
X=(\mathbb R^2)^3\simeq\mathbb R^6.
\]
For this choice, the compatibility condition on the reference measure in
the Pass--Shenfeld formulation is automatic; see
Corollary~\ref{cor:SO-delta0}. We use the quadratic barycentric Lagrangian with equal weights
\(\lambda_i=\frac13\),
\begin{equation}
L(v_1,v_2,v_3) = \frac12 \sum_{i,j=1}^3 \lambda_i\lambda_j |v_i-v_j|^2 = \frac13 \sum_{i=1}^3 |v_i-\bar v|^2, \quad \bar v=\frac13\sum_{i=1}^3v_i. \label{eq:numerical-barycentric-lagrangian}
\end{equation}
Since \(p=\delta_0\), the associated static cost is precisely the quadratic barycentric cost \(C_\lambda\) introduced in Section~\ref{sec:barycentric}. Thus the action penalizes relative motion between the three components,
while their common velocity is unpenalized. The corresponding classical
multi-marginal dynamics are those considered by Pass and
Shenfeld~\cite{pass2025dynamical}.

\subsection{Moving-frame formulation}

Write \(x=(x_1,x_2,x_3)\), with \(x_i\in\mathbb R^2\), and let
\(\mu_1,\mu_2,\mu_3\) be the prescribed terminal marginals. We seek a
curve of product-space measures satisfying
\[
\pi_0=\delta_0,
\qquad
(P_i)_\#\pi_1=\mu_i,
\quad i=1,2,3.
\]
Only the three terminal marginals are prescribed; the full terminal
coupling \(\pi_1\) remains an optimization variable.

For the numerical scheme, we restrict the rotations to one-parameter
subgroups. With
\[
J=
\begin{pmatrix}
0&-1\\
1&0
\end{pmatrix},
\qquad
R(\alpha)=\exp(\alpha J),
\]
we use
\begin{equation}
Q_t^\theta
=
\operatorname{diag}
\bigl(I,R(t\theta_2),R(t\theta_3)\bigr),
\qquad
A^\theta
=
\operatorname{diag}
\bigl(0,\theta_2J,\theta_3J\bigr).
\label{eq:numerical-rotations}
\end{equation}
The first component is fixed by the gauge \(\theta_1=0\), and the two
remaining angles are optimized. Since the time interval is \([0,1]\),
each \(\theta_i\) is both a constant angular velocity and its
corresponding terminal angle.

For a fixed \(\theta=(\theta_2,\theta_3)\), the moving-frame continuity
equation and action are
\begin{equation}
\partial_t\pi
+
\nabla_x\cdot
\bigl(m+\pi A^\theta x\bigr)
=
0,
\qquad
\mathcal J_\theta(\pi,m)
=
\int_0^1\int_X
L\!\left(
(Q_t^\theta)^{-1}
\frac{dm_t}{d\pi_t}
\right)
\,d\pi_t\,dt.
\label{eq:numerical-moving-frame}
\end{equation}
The inverse rotations are essential: the flux is expressed in the
ambient coordinates, whereas the barycentric Lagrangian is evaluated in
the moving frame. Although \(L\) is invariant under a common rotation of
all three blocks, it is not generally invariant under independent
rotations.

When \(\pi_t=\rho_t\,dx\) and \(\rho>0\), write
\(m=(m_1,m_2,m_3)\), with \(m_i\in\mathbb R^2\), and set
\[
\widehat m_i
=
(Q_{i,t}^{\theta})^{-1}m_i,
\qquad
\overline{\widehat m}
=
\frac13\sum_{i=1}^3\widehat m_i.
\]
Then the action in \eqref{eq:numerical-moving-frame} becomes
\begin{equation}
\mathcal J_\theta(\rho,m)
=
\int_0^1\int_X
\frac{1}{3\rho}
\sum_{i=1}^3
\left|
\widehat m_i-\overline{\widehat m}
\right|^2
\,dx\,dt.
\label{eq:invariant-barycentric-action}
\end{equation}
The minimization is subject to the continuity equation in \eqref{eq:numerical-moving-frame}, the initial condition $\pi_0=\delta_0$, and the three prescribed terminal marginal constraints. In the discrete scheme, the initial measure is represented by the unit-mass density $\delta_{0,h}$.

\subsection{Discrete primal--dual scheme}

We use a finite-volume discretization on a six-dimensional product grid.
The density is stored at cell centers and time nodes, while the six
momentum components are stored on their corresponding spatial faces and
time intervals. The initial density is the discrete Dirac mass at the
origin, and the boundary flux is set to zero.

The barycentric action couples the three momentum blocks at the same
point. We therefore average the nodal density in time and interpolate the
face-centered momentum to cell centers. Denoting these two operators by
\(M_t\) and \(C_h\), respectively, we introduce collocated variables
\((r,z)\) satisfying
\[
r=M_t\rho,
\qquad
z=C_hm.
\]
The discrete action \(\mathcal J_{\theta,h}(r,z)\) is obtained from
\eqref{eq:invariant-barycentric-action} by quadrature at cell centers
and time midpoints. The continuity equation continues to be evaluated
using the staggered variables \((\rho,m)\).

Let \(K_{\theta,h}(\rho,m)\) denote the discrete continuity residual,
and let \(T_i\) denote terminal marginalization. For fixed \(\theta\),
the discrete problem has the form
\begin{equation}
\begin{aligned}
\min_{\rho,m,r,z}\quad
    &\mathcal J_{\theta,h}(r,z),\\
\text{subject to}\quad
    &K_{\theta,h}(\rho,m)=0,\\
    &r=M_t\rho,\qquad z=C_hm,\\
    &\rho\geq 0,\qquad r\geq\varepsilon,\\
    &\rho^0=\delta_{0,h},\qquad
      T_i\rho^{N_t}=\mu_{i,h},
      \quad i=1,2,3.
\end{aligned}
\label{eq:numerical-discrete-problem}
\end{equation}
Here \(\delta_{0,h}\) is the unit-mass discrete Dirac. In the reported computations, we impose the floor $r\geq\varepsilon$ on the auxiliary density and project the nodal density onto $\rho^k\geq\varepsilon$ for $k=1,\ldots,N_t-1$. The initial density $\rho^0=\delta_{0,h}$ and the prescribed terminal marginals are kept fixed. 

We use a primal–dual splitting iteration based on \eqref{eq:numerical-discrete-problem}; see, for example, Chambolle and
Pock~\cite{chambolle2011first}, with the nodal projection described above. The treatment of the continuity multiplier is
related to the invariant two-marginal scheme
in~\cite{toukam2026dynamical}. The angles are held fixed during each inner block.

Let \(\phi\) be the continuity multiplier, \(\psi_i\) the terminal
marginal multipliers, and \(\eta,\xi\) the multipliers associated with
the two collocation constraints. With the signs used in the
implementation, the discrete saddle functional is
\begin{equation}
\begin{aligned}
\mathcal L_{\theta,h}
={}&
\mathcal J_{\theta,h}(r,z)
+
\langle\phi,K_{\theta,h}(\rho,m)\rangle\\
&+
\sum_{i=1}^3
\langle\psi_i,T_i\rho^{N_t}-\mu_{i,h}\rangle
+
\langle\eta,r-M_t\rho\rangle
+
\langle\xi,z-C_hm\rangle.
\end{aligned}
\label{eq:numerical-split-lagrangian}
\end{equation}
The pairings use the corresponding discrete quadrature weights.
For each dual variable \(\lambda\), the primal step uses the
extrapolated value
\[
\bar\lambda^{\,j}=2\lambda^j-\lambda^{j-1}.
\]

\paragraph{Coupled action update.}
At a fixed cell and time midpoint, the proximal step for
\((r,z)\) has inputs
\( s=r^j-\tau_\rho\bar\eta^{\,j},
\quad q=z^j-\tau_m\bar\xi^{\,j}. \)
Writing \(q=(q_1,q_2,q_3)\), define
\[
b_i=(Q_{i,t}^{\theta})^{-1}q_i,
\qquad
\bar b=\frac13\sum_{i=1}^3b_i,
\qquad
B=\sum_{i=1}^3|b_i-\bar b|^2.
\]
For a given \(r>0\), the rotated momentum update is
\begin{equation}
\widehat z_i
=
\bar b+
\frac{r}{r+\frac23\tau_m}(b_i-\bar b),
\qquad
z_i=Q_{i,t}^{\theta}\widehat z_i.
\label{eq:numerical-momentum-prox}
\end{equation}
The common moving-frame component is preserved, while the relative
components are contracted.

Substitution into the density optimality condition gives the scalar
function
\begin{equation}
F(r)
=
r-s
-
\frac{\tau_\rho B}
{3\left(r+\frac23\tau_m\right)^2},
\qquad
F'(r)
=
1+
\frac{2\tau_\rho B}
{3\left(r+\frac23\tau_m\right)^3}
>0.
\label{eq:numerical-density-root}
\end{equation}
The constrained update is \(r^{j+1}=\varepsilon\) if
\(F(\varepsilon)\geq0\); otherwise it is the unique root of
\(F(r)=0\) in \((\varepsilon,\infty)\). We compute this root
pointwise by bisection and then recover \(z^{j+1}\) from
\eqref{eq:numerical-momentum-prox}.

The nodal density and face-centered momentum are updated using the
adjoints of the discrete constraint operators. In particular,
\(C_h^*\) maps the contribution of the collocated momentum constraint
back to the face grids. The initial density remains fixed throughout
the iteration.

\paragraph{Dual update.}
After the primal step, the continuity multiplier is updated in a
discrete \(H^1\) metric:
\begin{equation}
H_h\delta\phi
=
\tau_\phi
K_{\theta,h}(\rho^{j+1},m^{j+1}),
\qquad
\phi^{j+1}=\phi^j+\delta\phi,
\qquad
H_h=I+G_t^*G_t+G_x^*G_x.
\label{eq:numerical-h1-update}
\end{equation}
Here \(G_t\) and \(G_x\) are the discrete temporal and spatial
gradients. The linear system is solved by conjugate gradients.

The terminal multipliers are updated from their marginal residuals,
and the auxiliary multipliers are updated from the two collocation
residuals:
\[
\begin{aligned}
\psi_i^{j+1}
&=
\psi_i^j+
\tau_\phi
\bigl(T_i\rho^{j+1,N_t}-\mu_{i,h}\bigr),\\
\eta^{j+1}
&=
\eta^j+
\tau_\phi
\bigl(r^{j+1}-M_t\rho^{j+1}\bigr),\\
\xi^{j+1}
&=
\xi^j+
\tau_\phi
\bigl(z^{j+1}-C_hm^{j+1}\bigr).
\end{aligned}
\]
Before the first inner block, \(\phi\) is initialized by one
\(H^1\) continuity-dual update from zero. After each block, the
primal and dual variables are passed to the next block, together with
the previous dual iterates required for extrapolation. The number of
inner iterations is prescribed.

\subsection{Update of the rotational variables}

After each fixed-angle inner block, we update the two free angles from
the current primal--dual state. The angles enter both the continuity equation and the moving-frame action, so both contributions are included
in the update. At a cell and time midpoint, set
\(b_i=(Q_{i,t}^{\theta})^{-1}z_i, \quad
\bar b=\frac13\sum_{j=1}^3b_j.\) Holding \((r,z)\) fixed, differentiation of the action density gives for $f_\theta= \frac{1}{3r}\sum_j |b_j-\bar b|^2$
\begin{equation}
\frac{\partial f_\theta}{\partial\theta_i}
=
-\frac{2t}{3r}
(b_i-\bar b)\cdot Jb_i,
\qquad i=2,3.
\label{eq:numerical-action-angle-derivative}
\end{equation}
The action contribution is obtained by summing
\eqref{eq:numerical-action-angle-derivative} over the discrete
space--time grid. The bound \(r\geq\varepsilon\) makes this expression
well defined at the auxiliary iterates.

For the continuity contribution, let \(S_{i,h}\) denote the discrete
counterpart of
\[
S_i
=
\int_0^1\int_X
\rho_t(x)\,
\nabla_{x_i}\phi_t(x)\,
x_i^\top
\,dx\,dt,
\]
computed using the face-grid conventions of the continuity operator.
Its contribution to the angle derivative is
\[
-\langle S_{i,h},J\rangle_F.
\]
If \(g_{i,h}\) denotes the sum of the action and continuity
contributions, the scalar update is
\begin{equation}
\theta_i^{n+1}
=
\theta_i^n-\frac{\tau_E}{2}g_{i,h},
\qquad i=2,3.
\label{eq:numerical-angle-update}
\end{equation}
The factor \(1/2\) corresponds to the Frobenius metric on the generators:
\(\|\theta_iJ\|_F^2=2\theta_i^2\). The first angle remains fixed at
\(\theta_1=0\).

The algorithm therefore alternates between a prescribed number of
fixed-angle primal--dual iterations and an update of the relative
rotations. The continuity term accounts for the rotational drift,
while the action term accounts for the independent rotations inside the
barycentric Lagrangian.

\subsection{Numerical illustration}
\label{subsec:numerical-illustration}

We consider three marginals in dimension two with equal barycentric
weights. The initial joint measure is a Dirac mass at the origin
of $(\mathbb R^2)^3$, and we prescribe only the terminal marginals.
Let $R_\alpha$ denote planar rotation by $\alpha$ and set
$(\alpha_1,\alpha_2,\alpha_3)=(0^\circ,30^\circ,-35^\circ)$.
The prescribed marginals $\mu_j$ have densities $f_j(x)=f(R_{-\alpha_j}x)$,
where for $x=(u,v)$ in the open unit disk,
\[
    f(x)=\frac{1}{Z}\exp\!\left(
        -\frac12\left(\frac{u^2}{0.48^2}+\frac{v^2}{0.20^2}\right)
        -\frac{1}{1-|x|^2}
    \right),
\]
with $f=0$ elsewhere and $Z$ chosen so that $\int_{\mathbb R^2}f(x)\,dx=1$.
The unit disk is invariant under rotations as requested in Section \ref{sec:SOdynamictostaticmmot}.

The coupling
\[
    \gamma_{\mathrm{ref}}
    =(\operatorname{id},R_{\alpha_2},R_{\alpha_3})_\#\mu_1
\]
has the prescribed marginals. At the reference angles, applying
$R_{-\alpha_j}$ to the $j$th coordinate sends each tuple
$(x,R_{\alpha_2}x,R_{\alpha_3}x)$ to $(x,x,x)$. The quadratic
barycentric cost vanishes on these aligned tuples. Since the cost
is nonnegative, the continuous invariant value is zero.

\begin{figure}[H]
    \centering
    \includegraphics[width=\linewidth]{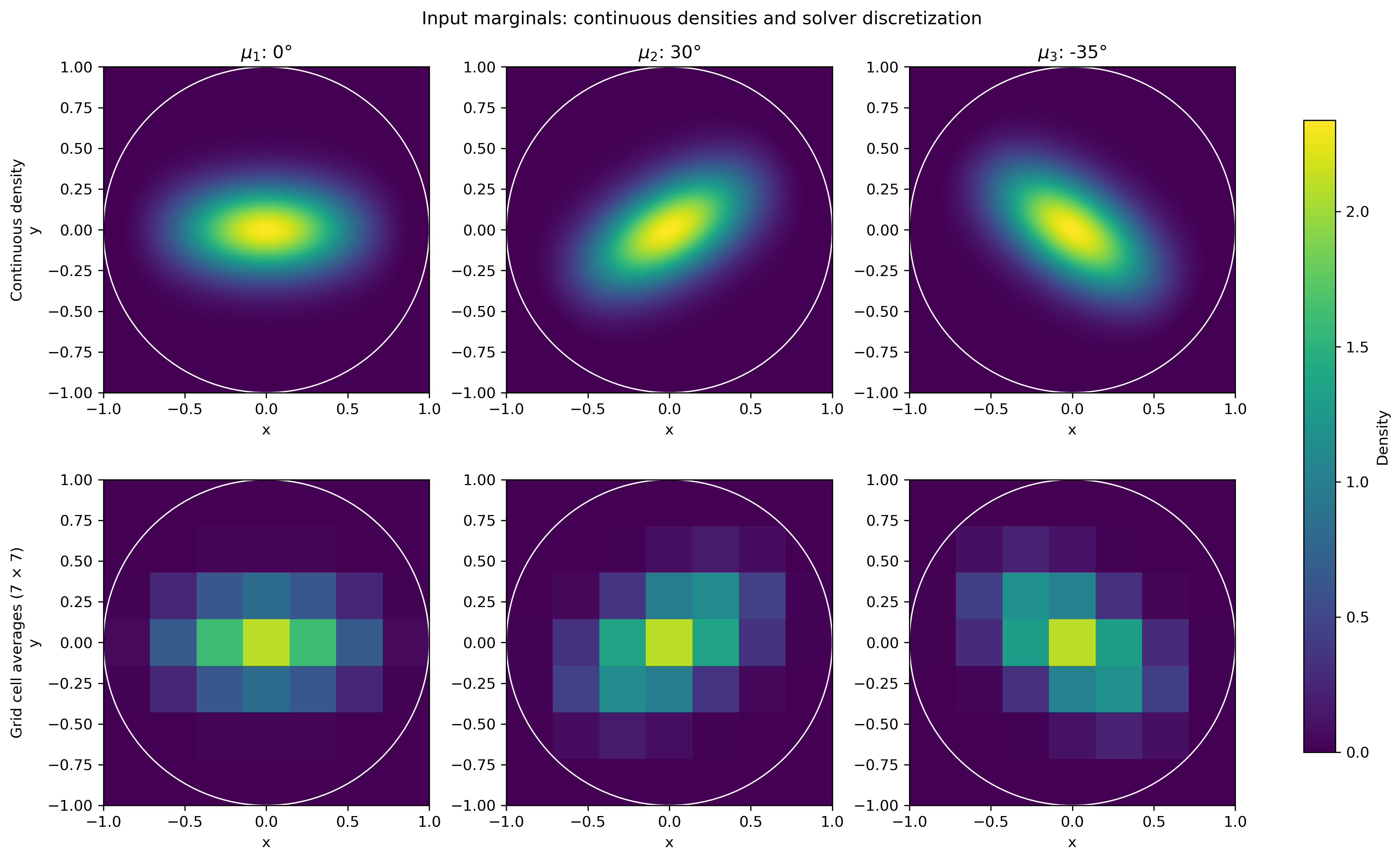}
    \caption{Continuous terminal densities (top) and their normalized
    $7\times 7$ cell averages used in the computation (bottom). The
    white circle marks the boundary of the unit disk.}
    \label{fig:disk-input-marginals}
\end{figure}

We use $N=7$ Cartesian cells per coordinate on $[-1,1]^6$, with
$h=2/7$ and $N_t=8$ uniform time steps. We approximate the cell
averages of each prescribed density by Gauss--Legendre quadrature with
eight nodes per coordinate and normalize each discrete marginal
separately. Figure~\ref{fig:disk-input-marginals} shows both
representations. A generic rotation does not preserve the Cartesian
cells, so cell averaging does not commute with arbitrary rotations.
The input angles are therefore references for the continuous alignment.

We fix $\theta_1=0$ in both computations. The classical scheme keeps
$\theta_2=\theta_3=0$, while the invariant scheme initializes these
angles at zero and updates them after each block. Both methods use
$500$ outer blocks of three PDHG steps each, for a total of $1500$
PDHG steps per method. The step sizes are
$\tau_\rho=\tau_m=\tau_\phi=0.2$ and $\tau_E=0.9$ for the angle update.
The density floor used in the computation is $10^{-8}$.

\begin{figure}[H]
    \centering
    \includegraphics[width=\linewidth]{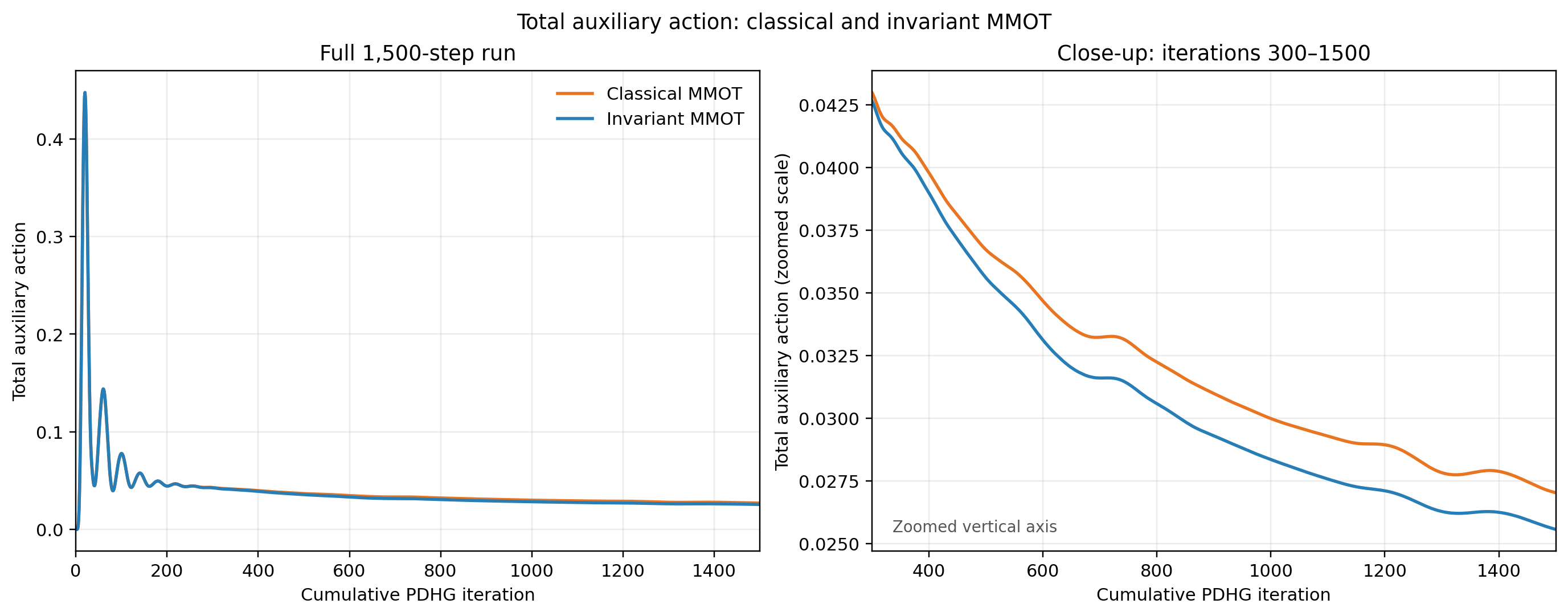}

    \medskip

    \includegraphics[width=0.63\linewidth]{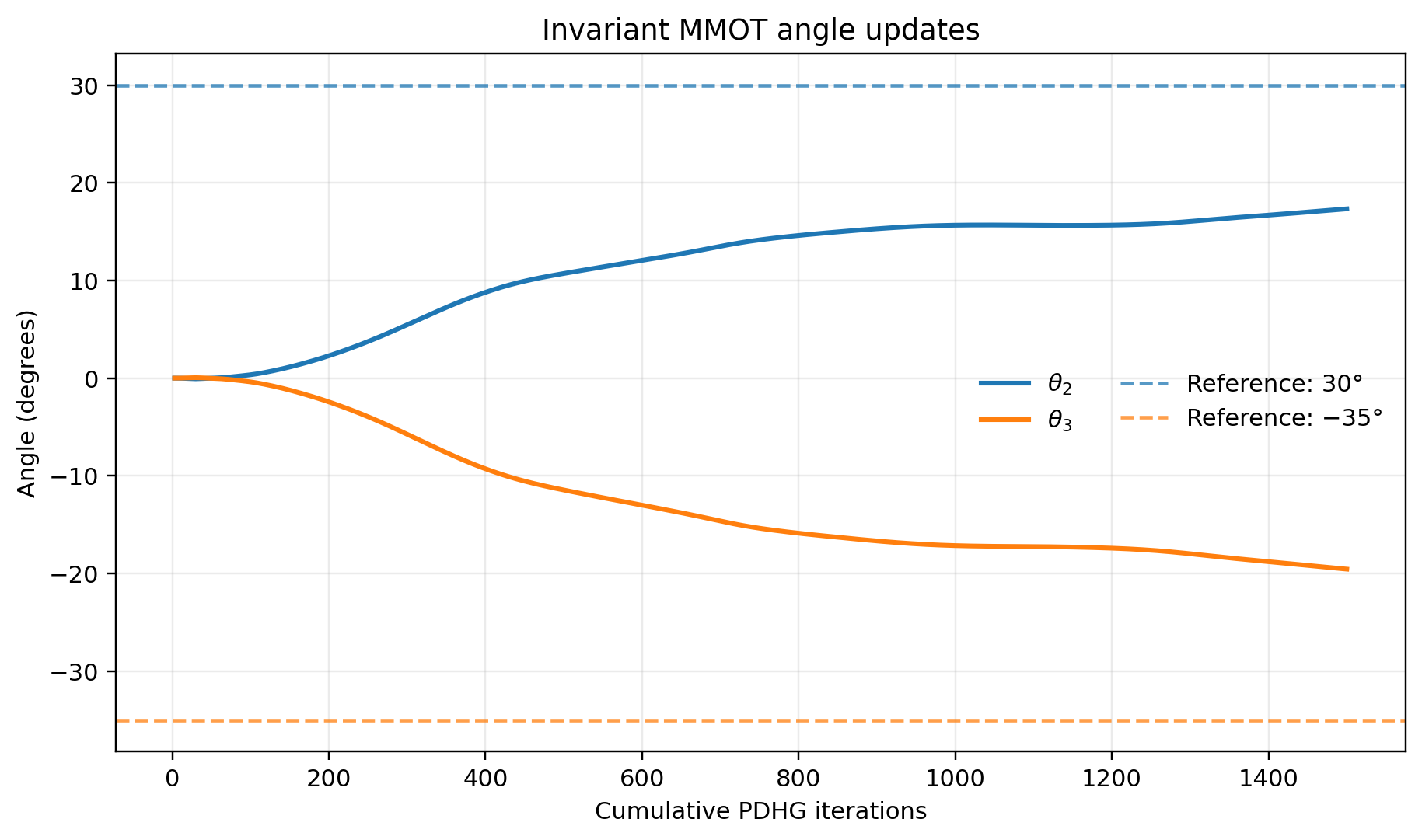}
    \caption{Auxiliary action for both methods over the full run and
    over steps $300$--$1500$ (top). Angles in the invariant computation
    after each outer update (bottom). The dashed lines mark the input
    angles, defined modulo $180^\circ$ by the symmetry of the densities.}
    \label{fig:action-angles}
\end{figure}

Figure~\ref{fig:action-angles} shows the barycentric action evaluated
on the auxiliary variables $(r,z)$ and the angle history. The invariant
action is lower at every recorded step from $300$ to $1500$ and is
$5.4\%$ lower at the last step. After the final angle update,
$(\theta_2,\theta_3)\simeq(17.33^\circ,-19.56^\circ)$.
The updates thus partially align the marginals over this budget.
At the final iterates, the invariant computation has a smaller
terminal marginal residual and a larger continuity residual
(Table~\ref{tab:numerical-diagnostics}).

\begin{table}[H]
    \centering 
     \caption{Diagnostics after $1500$ PDHG steps per method. The
    increment of $(\rho,m,\phi)$ across the last block is measured
    in the discrete $L^2\times L^2\times H^1$ norm. The residuals are absolute, quadrature-weighted discrete $L^2$ norms: the continuity and link residuals use the weight $\Delta t\,h^6$, where $\Delta t=1/N_t$, and the terminal marginal residual uses the product norm of the three marginal defects with weight $h^2$.}\label{tab:numerical-diagnostics}
    \begin{tabular}{lcc}
        \hline
        Diagnostic & Classical & Invariant \\
        \hline
        Auxiliary action            & $2.7025\times10^{-2}$ & $2.5561\times10^{-2}$ \\
        Increment of $(\rho,m,\phi)$ & $8.7194\times10^{-3}$ & $9.1916\times10^{-3}$ \\
        Continuity residual         & $8.6459\times10^{-2}$ & $9.2265\times10^{-2}$ \\
        Terminal marginal residual  & $1.2190\times10^{-3}$ & $1.0619\times10^{-3}$ \\
        Density link residual       & $9.8487\times10^{-4}$ & $8.8991\times10^{-4}$ \\
        Momentum link residual      & $1.2983\times10^{-2}$ & $1.3956\times10^{-2}$ \\
       Wall-clock time (s) & $11\,719.07$ & $11\,630.38$ \\         \hline
    \end{tabular}
\end{table}

\begin{figure}[H]
    \centering
    \includegraphics[width=\linewidth]{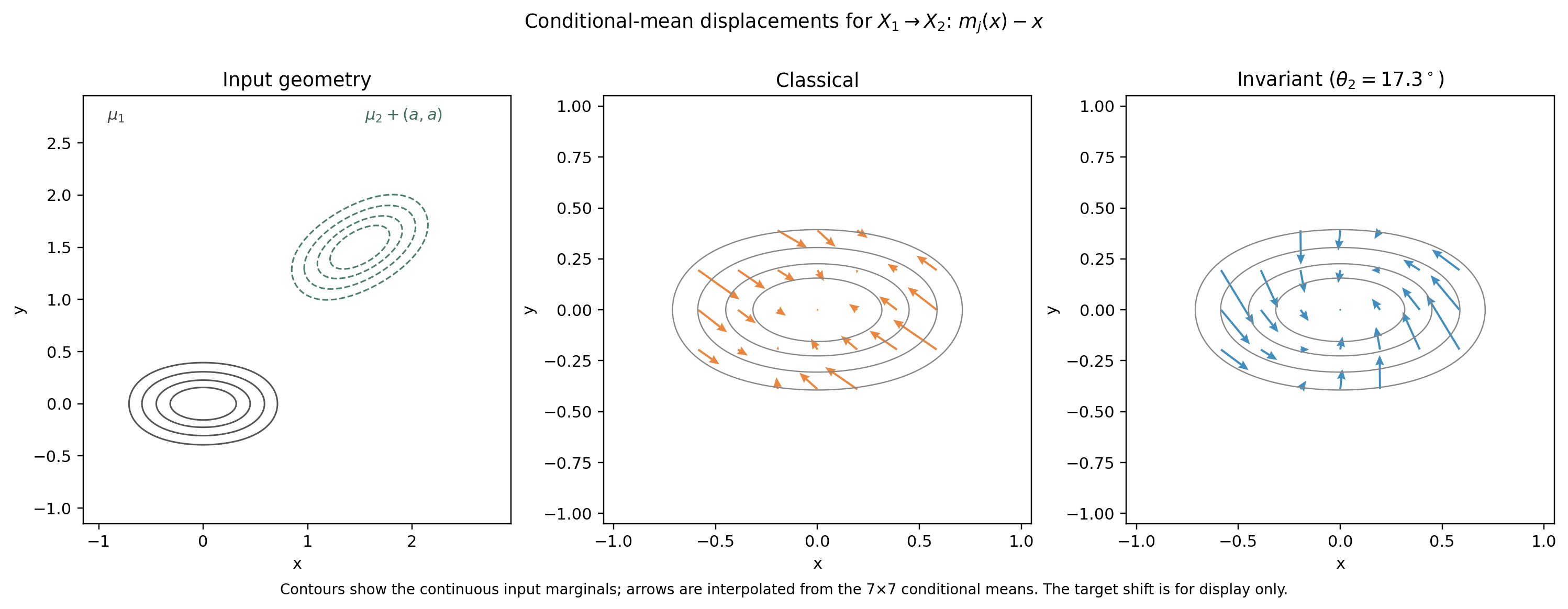}

    \medskip

    \includegraphics[width=\linewidth]{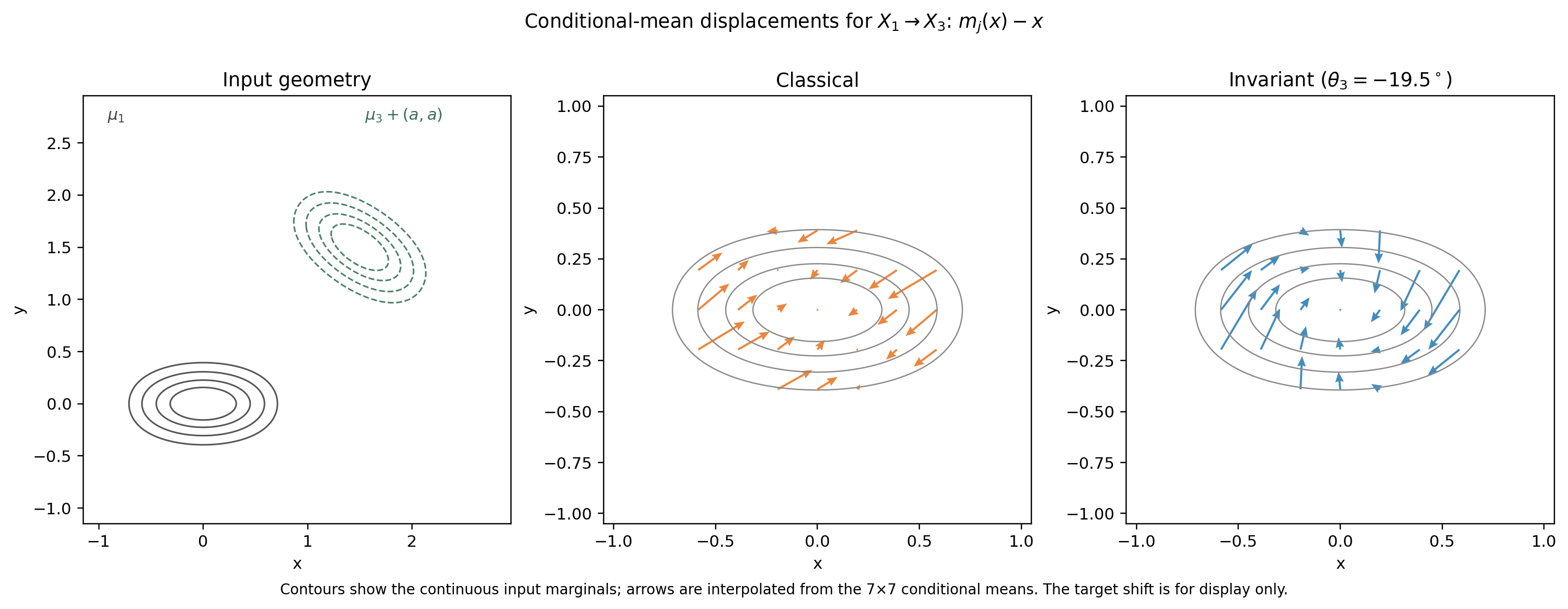}
    \caption{Conditional mean displacements from the first marginal
    to the second (top) and third (bottom). In each row, the left
    panel shows the continuous input contours with the target
    translated by $(1.5,1.5)$ for display. The centre and right
    panels show the classical and invariant displacements on the
    same scale. The arrows use the original coordinates.}
    \label{fig:conditional-mean-displacements}
\end{figure}

To visualize the terminal coupling, we take conditional means as in
Pass and Shenfeld~\cite[Section~4.3.1]{pass2025dynamical}, using
Euclidean coordinates here. Let $G_h$ be the grid of two-dimensional
cell centres and let $\gamma_h=h^6\rho_h(1,\cdot)$ be the terminal
array of cell masses. Summing over the remaining coordinate gives
the pair masses $\gamma_{1j,h}(x,y)$. The conditional mean under
the normalized terminal law is
\[
    m_{j,h}(x)=\mathbb E[X_j\mid X_1=x]
    =\frac{\displaystyle\sum_{y\in G_h}y\,\gamma_{1j,h}(x,y)}
           {\displaystyle\sum_{y\in G_h}\gamma_{1j,h}(x,y)},
    \qquad j=2,3.
\]
We omit source cells whose computed mass is at most $10^{-6}$ times
the largest source cell mass. Since the prescribed marginals are
absolutely continuous and compactly supported, the theorem of
Gangbo and {\'S}wi{\k{e}}ch~\cite[Theorem~2.1 and Corollary~2.2]{gangbo1998optimal}
applies to the continuous equal-weight quadratic barycentric problem
for each fixed choice of the angles. Rotations preserve absolute
continuity, and the optimal coupling in the original coordinates
has the form $\gamma=(\operatorname{id},T_2,T_3)_\#\mu_1$. Hence
$\mathbb E_\gamma[X_j\mid X_1=x]=T_j(x)$ for $\mu_1$-almost every $x$.
For the reference coupling $\gamma_{\mathrm{ref}}$, these maps are
$T_j(x)=R_{\alpha_j}x$. This provides the continuous motivation for visualizing the discrete terminal coupling through conditional means as shown in Figure~\ref{fig:conditional-mean-displacements}.
The implementation, saved numerical results, and scripts for reproducing
the figures are available at
\url{https://github.com/kevineTouk/Dynamical-Invariant-MMOT}.
\section*{Acknowledgments}
I am grateful to Max K. von Renesse for helpful discussions and, in particular,
for suggesting the extension of the dynamical formulation to the Riemannian
manifold setting.
\printbibliography
\end{document}